\documentclass{amsart}
\usepackage[dvipsnames]{xcolor}
\usepackage{amsmath}
\usepackage{amssymb}
\usepackage{mathrsfs}
\usepackage{amscd}
\usepackage[all,knot,arc]{xy}
\usepackage{graphicx}
\usepackage{tikz,tikz-cd}
\usetikzlibrary{arrows,positioning,shapes,decorations.pathreplacing}
\usepackage{subfigure}
\usepackage{booktabs}
\usepackage{verbatim}
\usepackage[plainpages]{hyperref}

\usepackage{enumitem,booktabs,array}

\usepackage{caption}

\usepackage{cleveref}

\newtheorem{theorem}{Theorem}[section] 
\newtheorem{lemma}[theorem]{Lemma}
\newtheorem{corollary}[theorem]{Corollary}

\newtheorem{proposition}[theorem]{Proposition} 

\newtheorem*{thm}{Theorem}
\newtheorem*{cor}{Corollary}

\theoremstyle{definition}

\newtheorem{example}[theorem]{Example}

\newtheorem{remark}[theorem]{Remark}
\newtheorem*{ack}{Acknowledgements}

\numberwithin{equation}{section}

\numberwithin{figure}{section}

\newcounter{first}
{\end{list}}

\newif\ifpic
\picfalse    % no pictures
\pictrue   % with pictures

\newcommand{\A}{\ensuremath{\mathcal A}}

\newcommand{\B}{\ensuremath{\mathcal B}}
\newcommand{\cC}{\ensuremath{\mathcal C}}
\newcommand{\cV}{\ensuremath{\mathcal V}}
\newcommand{\cU}{\ensuremath{\mathcal U}}

\newcommand{\C}{\ensuremath{\mathbb C}}

\newcommand{\Z}{\ensuremath{\mathbb Z}}
\newcommand{\PP}{\ensuremath{\mathbb P}}

\renewcommand{\bar}{\overline}
\renewcommand{\b}[1]{\mathbf{#1}}

\newcommand{\dlog}{\operatorname{dlog}}

\newcommand{\sK}{\mathsf{K}} 
\newcommand{\sA}{\mathsf{A}}
\newcommand{\sd}{\mathsf{d}}
\newcommand{\s}{s}
\newcommand{\EE}{\mathsf{E}}
\newcommand{\II}{\mathsf{I}}

\DeclareMathOperator{\Conf}{Conf}

\newcommand{\set}[1]{\left\{#1\right\}}

\title{
Resonance of type C toric arrangements
}
\author{Daniel C.~Cohen}
\address{Department of Mathematics, Louisiana State University, Baton Rouge, LA, USA}
\email{\url{cohen@math.lsu.edu}}

\author{Yongho Lee}
\address{Department of Mathematics, Louisiana State University, Baton Rouge, LA, USA}
\email{\url{ylee46@lsu.edu}}


\begin{document}

\begin{abstract}
We determine the structure of the first resonance variety of the cohomology ring of the complement of the type C toric arrangement.
\end{abstract}

\maketitle

\section{Introduction}
The type C Weyl group, the hyperoctahedral group, $W_n=\Z_2\wr\Sigma_n=(\Z_2)^n \rtimes \Sigma_n$
acts on the torus $T=(\C^\times)^n=\bigl\{\b{x}=(x_1,\dots,x_n) \in \C^n \bigm|  x_1\cdots x_n \neq 0\bigr\}$. The symmetric group $\Sigma_n$ 
acts by permuting coordinates, and $(\Z_2)^n$ acts by inverting coordinates, the $i$-th copy of $\Z_2$ 
inverting the $i$-th coordinate. The hypertori fixed by this action comprise the type C toric arrangement $\cC_n=\{H_i^{}\mid 1\le i \le n\}\cup\{H_{i,j}^{},H_{i,j}'^{}\mid 1\le i<j \le n\}$, where
\[
H_i^{}=\{\b{x}\in T\mid x_i^2=1\},\quad
H_{i,j}^{}=\{\b{x}\in T\mid x_i=x_j\},\quad H_{i,j}'^{}=\{\b{x}\in T\mid x_ix_j=1\}.
\]
Note that 
$H_i^{}=H_i^{+}\cup H_i^{-}$ 
has two connected components,  
$H_i^{\pm}=\{\b{x}\in T \mid x_i=\pm 1\}$.

Let $M(\cC_n)=T\smallsetminus \bigcup_{H\in\cC_n}H$  be the complement of the arrangement $\cC_n$ in $T$, 
\begin{equation} \label{eq:complement}
M(\cC_n)=\Bigl\{\mathbf{x} \in T \Bigm| \prod_{1\le i\le n}(x_i^2-1) \hskip -5pt \prod_{1\le i<j\le n}  \hskip -5pt (x_j-x_i)(x_ix_j-1)\neq 0 \Bigr\}.
\end{equation}
Results of Xicot\'encatl \cite{X} and Bibby-Delucchi \cite{BD} imply that the complement sits atop a tower of fiber bundles
\begin{equation} \label{eq:bundle}
\begin{array}{ccccccccl}
M(\cC_n) &\longrightarrow &M(\cC_{n-1}) &\longrightarrow &\cdots &\longrightarrow &M(\cC_2) &\longrightarrow &M(\cC_1),\\ 
\scriptstyle{(x_1,\dots,x_n)} & \longmapsto &\scriptstyle{(x_1,\dots,x_{n-1})}&&&&\scriptstyle{(x_1,x_2)}&\longmapsto &\scriptstyle{x_1}
\end{array}
\end{equation}
that the fundamental group $\pi=\pi_1(M(\cC_n))$ is an almost-direct product of free groups in the sense of Falk-Randell \cite{FR}, and that $M(\cC_n)$ is a $K(\pi,1)$-space. These features were subsequently used in \cite{BCD} to find an explicit presentation of the cohomology ring of $M(\cC_n)$
(see \Cref{thm:cohoCn} below). The purpose of this paper determine the structure of the first resonance variety of this cohomology ring.

Let $\sA=\bigoplus_{k=0}^n \sA^k$ be a finite-dimensional, graded, connected 
algebra over $\C$.   
Since $a\cdot a=0$ for each $a\in \sA^1$, multiplication 
by $a$ defines a cochain complex 
\begin{equation}\label{eq:aomoto}
(\sA,\sd^a):\quad \sA^0\xrightarrow{\quad \sd^a\quad} \sA^1 \xrightarrow{\quad \sd^a\quad} \sA^2 \xrightarrow{\quad \sd^a\quad} \cdots\cdots \xrightarrow{\quad \sd^a\quad} \sA^n,
\end{equation}
where $\sd^a(x)=a\cdot x$.  
The resonance varieties of $\sA$ are the 
jumping loci for the cohomology of these complexes:
$R^{j}_{d}(\sA)=\set{a\in \sA^1 \mid \dim_{\C} H^j(\sA,\sd^a) \ge d}$.  As shown by Falk \cite{Falk} in the context of hyperplane arrangements and Orlik-Solomon algebras, these algebraic subvarieties of $\sA^1$ are isomorphism-type invariants of the algebra $\sA$.  
They have 
been the subject of considerable interest, particularly 
in the context of arrangements and related areas, see, for instance, 
Dimca-Papadima-Suciu \cite{DPS}, Suciu \cite{Suciu}, Yuzvinsky \cite{Yuz}, and references therein. 
We focus on the first resonance variety $R^1(\sA)=\set{a\in \sA^1 \mid H^1(\sA,\sd^a)\neq 0}$, which may equivalently be described as
\begin{equation}\label{eq:R1}
R^1(\sA)=\set{a\in \sA^1 \mid \exists\ b  \in \sA^1 \text{\ with\ } b\notin \langle a\rangle \ \text{and}\ a\cdot  b=0},
\end{equation}
where 
$\langle v_1,\dots,v_r\rangle$ denotes the subspace spanned by $v_1,\dots,v_r$.

When $\sA=H^*(M(\A)):=H^*(M(\A);\C)$ is the cohomology ring of the complement of an arrangement $\A$, we refer to $R^1(\sA)$ as the first resonance variety of the arrangement $\A$, and write $R^1(\A)=R^1(\sA)$. In this paper, we determine the first resonance varieties of toric arrangements $\cC_{n}^{k}$ in a family including the type C toric arrangement $\cC_n=\cC_{n}^{0}$. From \eqref{eq:bundle}, forgetting the last $n-k$ coordinates gives rise to a fiber bundle $M(\cC_n)\to M(\cC_k)$ (when $k=0$, take $M(\cC_0)$ to be a point). The fiber of this bundle, obtained by fixing the first $k$ coordinates at a point in $M(\cC_k)$, may be realized as the complement $M(\cC_{n}^{k})$ in $(\C^\times)^{n-k}$ of a toric arrangement $\cC_{n}^{k}$. In analogy with the Schechtman-Varchenko discriminantal hyperplane arrangement $\A_{n}^{k}$ of \cite{SV}, whose complement is the fiber of the classical Fadell-Neuwirth bundle 
$\Conf_n(\C)\to\Conf_k(\C)$ of (ordered) configuration spaces, we call $\cC_{n}^{k}$ a type C discriminantal toric arrangement. Note that $M(\cC_{n}^{k})$  is a $K(\pi,1)$-space.

The first cohomology $H^1(M(\cC_n))$ is a vector space of dimension $(n+1)^2-\nolinebreak[4]1$, with basis in correspondence with the $n$ coordinate hyperplanes and the $2n+2\binom{n}{2}$ (connected) hypertori in $\cC_n$. More generally, $H^1(M(\cC_{n}^{k}))$ is a vector space of dimension $(n+1)^2-(k+1)^2$. Our main result may be expressed as follows 
(see \Cref{thm:Main} below for a more explicit statement).

\begin{thm} \label{thm:MainIntro}
For each $k$, $0 \le k < n$, the first resonance variety $R^1(\cC_{n}^{k})$ of the type $\mathrm{C}$ discriminantal toric arrangement $\cC_{n}^{k}$ is a union of linear subspaces of $H^1(M(\cC_{n}^{k}))$ of dimensions $2$, $3$, and $2k+3$, pairwise intersecting only at the origin. 
The variety $R^1(\cC_{n}^{k})$ has 
$\binom{n-k}2\bigl[16+25k+9\binom k2\bigr]
+\binom{n-k}3\bigl[25+9k\bigr]
+9\binom{n-k}4
$
components of dimension $2$, $\binom{n-k}{2}$ components of dimension $3$, and $n-k$ components of dimension $2k+3$.
\end{thm}
In particular, $R^1(\cC_n)$, the first resonance variety of the type C toric arrangement $\cC_n=\cC_{n}^{0}$, is the union of $16\binom n2+25\binom n3+9\binom n4$ components of dimension $2$ and $n+\binom n2$ components of dimension $3$ (see \Cref{thm:MainCn}).

Recall that the corank of a group $G$ is the largest natural number $k$ for which the free group $F_k$ is an epimorphic image of $G$. 
As an immediate consequence of our main theorem, we obtain the following.

\begin{cor} \label{cor:corank}
The corank of $\pi_1(M(\cC_{n}^{k}))$, the fundamental group of the complement of the type {\rm{C}} discriminantal toric arrangement $\cC_{n}^{k}$, 
is equal to $2k+3$.
\end{cor}

In particular, the corank of $\pi_1(M(\cC_{n}))$, the fundamental group of the complement of the type C toric arrangement  $\cC_n=\cC_{n}^{0}$, is equal to $3$.

\medskip

This paper is structured as follows. In \Cref{sec:master}, we discuss a method for producing 
subspaces contained in the first resonance variety of an affine hypersurface arrangement. This, together with the action of the Weyl group, is used in \Cref{sec:Cres} to describe the first resonance variety of the type $\mathrm{C}$ toric arrangement. 
Requisite properties of type $\mathrm{C}$ discriminantal toric arrangements are discussed in \Cref{sec:disc}, and the main results of the paper, giving explicit descriptions of the first resonance varieties of these arrangements, are presented in \Cref{sec:discres}. The final three sections of the paper are devoted to the proofs of these results.

\section{Resonance from families of master functions} \label{sec:master}
For an algebra $\sA=\bigoplus_{k=0}^n \sA^k$, call a subspace $S \subset \sA^1$ \emph{isotropic} if $a\cdot b=0$ for all $a,b\in S$. Observe that if $S$ is an isotropic subspace of dimension at least two, then $S \subset R^1(\sA)$. In this section, we present a means for exhibiting isotropic subspaces in the case where $\sA$ is the cohomology ring of the complement of a hypersurface arrangement in $\C^n$. This may be viewed as an instance of an admissible map, of known significance in the study of cohomology jump loci, see, for instance, the exposition in \cite[\S 6]{DPS}.

Let $\mathcal A=\{H_1,\dots,H_k\}$ be an arrangement of hypersurfaces in $\C^n$ defined by irreducible, pairwise relatively prime polynomials $f_1,\dots,f_k$, so that $H_i=V(f_i)$ is given by the vanishing of $f_i$. Let $M(\A)=\C^n\smallsetminus \bigcup_{i=1}^k H_i$ be the complement. 
Abusing notation, we denote the cohomology class of the logarithmic differential form $\mathrm{dlog} f_i$ by the same symbol. 
One can check that the assumptions on the polynomials $f_i$ ensure that the set of cohomology classes $\{\mathrm{dlog}f_i \mid 1\le i \le k\}$ is linearly independent in $H^1(M(\A))$.

Let $\b{m}=(m_1,\dots,m_k)$ be a $k$-tuple of nonnegative integers. Following Varchenko \cite{V}, we call $\Phi[\b{m}]=f_1^{m_1}\cdots f_k^{m_k}$ 
a \emph{polynomial master function} for the arrangement $\A$. We use families of such functions to produce isotropic subspaces of $H^1(M(\A))$.

\begin{proposition} \label{prop:master}
Let $\mathcal{F}=\bigl\{\Phi[{\mathbf{m}_0}], \Phi[{\mathbf{m}_1}], \dots, \Phi[{\mathbf{m}_q}] \bigr\}$ be a family of polynomial master functions for the hypersurface arrangement $\A$. If $q\ge 2$ and the vector space of polynomials spanned by $\mathcal{F}$ has dimension $2$, then
\[
S=\bigl\langle\, \mathrm{d log}\bigl( \Phi[{\mathbf{m}_j}]\big/ \Phi[{\mathbf{m}_i}]\bigr)  \bigm|   0\le i<j\le q\bigr\rangle
\]
is an isotropic subspace of $H^1(M(\A))$.

If the set of vectors $\bigl\{\mathbf{m}_0,\mathbf{m}_1,\dots,\mathbf{m}_q\bigr\}$ is affinely independent, then $\dim\,S=q$.
\end{proposition}
\begin{proof}
Write $\Phi_j=\Phi[\mathbf m_j]$. Reordering if necessary, we may assume that $\{\Phi_0,\Phi_1\}$ is a basis for the vector space spanned by the polynomials in $\mathcal F$. Write $\Phi_j=a_j\Phi_0+b_j\Phi_1$, let $Q=\{[a_j:b_j] \mid 0\le j \le q\}$ be the corresponding set of points in $\C\PP^1$, and note that 
$|Q|\ge 2$. Define
\begin{equation} \label{eq:admissible} 
\varphi\colon M(\A) \longrightarrow \C\PP^1\smallsetminus Q,\quad \varphi(\b{x})=[\Phi_0(\b{x}):\Phi_1(\b{x})].
\end{equation}
Checking that the subspace $S\subset H^1(M(\A))$ is given by $S=\varphi^*(H^1(\C\PP^1\smallsetminus Q))$, we conclude that $S$ is isotropic.

The subspace $S$ is spanned by the classes
\[u_j=\mathrm{dlog}(\Phi_j/\Phi_0)=\sum_{i=1}^k(\mathbf m_j-\mathbf m_0)_i\,\mathrm{dlog}f_i, \quad 1\le j\le q,
\]
where $(\b m)_i$ denotes the $i$-th component of the vector $\b m$.
If $\sum_jc_ju_j=0$, the linear independence of the classes $\mathrm{dlog}f_i$ gives 
$\sum_jc_j(\mathbf m_j-\mathbf m_0)=0$.
If, moreover, $\{\mathbf m_0,\dots,\mathbf m_q\}$ is affinely independent, then $c_1=\dots=c_q=0$, 
and $\dim S=q$. 
\end{proof}

\begin{example} \label{ex:Sij}
From \eqref{eq:complement}, the complement of the type C toric arrangement in $T$ may be realized as
\[
M(\cC_n)=\Bigl\{\mathbf{x} \in \C^n \Bigm| \prod_{1\le i\le n}x_i(x_i-1)(x_i+1) \hskip -5pt \prod_{1\le i<j\le n}  \hskip -5pt (x_j-x_i)(x_ix_j-1)\neq 0 \Bigr\},
\]
a hypersurface arrangement complement in $\C^n$. Consequently, \Cref{prop:master} may be used to exhibit isotropic subspaces in $H^1(M(\cC_n))$. 
For instance, for $n\ge 2$, it is readily checked that the family of polynomial master functions 
\[
\mathcal{F}=\{(x_2-x_1)(x_1x_2-1),\ x_1(x_2-1)^2,\ (x_1-1)^2x_2\}
\]
satisfies the hypotheses of the proposition, yielding a $2$-dimensional isotropic subspace $S\subset H^1(M(\cC_n))$ with basis
\[
\left\{\mathrm{d log}\bigl[x_1(x_2-1)^2\big/(x_2-x_1)(x_1x_1-1)\bigr],
\mathrm{dlog}\bigl[(x_1-1)^2x_2\big/(x_2-x_1)(x_1x_2-1)\bigr]\right\}.
\]
\end{example}

\section{Resonance of the type C toric arrangement} \label{sec:Cres}
In this section, we provide an explicit description of the first resonance variety of the type C toric arrangement $\cC_{n}$.

The first cohomology of the complement of the arrangement $\cC_n$ has basis in correspondence with the coordinate hyperplanes in $\C^n$ and the (irreducible) hypertori in $\cC_n$. These hypertori are defined by polynomials
\begin{equation*} \label{eq:Cpolys}
\begin{alignedat}{4}
  p_i &= x_i-1, & \quad n_i &= x_i+1 \quad &&(1\le i\le n),  \\
  f_{i,j} &= x_j-x_i, & \quad g_{i,j} &= x_ix_j-1 \quad &&(1\le i<j\le n).  
\end{alignedat}
\end{equation*}
Write
\[
\zeta_i=\dlog(x_i),\ \rho_i=\dlog(p_i),\ \eta_i=\dlog(n_i),\ \alpha_{i,j}=\dlog(f_{i,j}),\ \beta_{i,j}=\dlog(g_{i,j}).
\]
Then, identifying logarithmic one-forms with the cohomology classes they represent,  
\begin{equation} \label{eq:basis}
\{\zeta_i,\ \rho_i,\ \eta_i\ (1\le i\le n),\ \alpha_{i,j},\ \beta_{i,j}\ (1\le i<j\le n)\}
\end{equation}
is a basis for $H^1(M(\cC_n))$, see \cite{CDDMP,BCD}. 

The integral cohomology ring of $M(\cC_n)$ was determined in \cite{BCD}. We recall the description (with complex coefficients). 
Let $\EE_n=\bigwedge[H^1(M(\cC_n))]$ be the exterior algebra 
generated by 
$\zeta_i,\rho_i,\eta_i$ ($1\le i \le n$), $\alpha_{i,j},\beta_{i,j}$ ($1\le i<j\le n$).

\begin{theorem}[{\cite[Theorem 7.2]{BCD}}] \label{thm:cohoCn}
The cohomology ring $H^*(M(\cC_n)) \cong \EE_n/{\II_n}$ is isomorphic to the quotient of the exterior algebra $\EE_n$ by the ideal ${\II_n}$ generated
by

\smallskip

\noindent \hskip 8pt 
{\color{blue}{$\left.
\begin{array}{l}\color{black}{\zeta_i\cdot \rho_i,\quad   \zeta_i\cdot \eta_i,\quad   \rho_i\cdot \eta_i,} \end{array}\ \right\}$\ \small{$\substack{1\le i \le n}$}}}

\smallskip

\noindent{\color{blue}{
$\left.
\begin{array}{l} 
\color{black}{( \zeta_j- \zeta_i)( \alpha_{i,j}- \zeta_i),\quad  
( \rho_j- \rho_i)( \alpha_{i,j}- \rho_i),\quad 
( \eta_j- \eta_i)( \alpha_{i,j}- \eta_i),  }\\
\color{black}{(\rho_j+ \zeta_i-\rho_i)(\beta_{i,j}-\rho_i),\hskip 9pt \quad 
(\eta_j+ \zeta_i-\eta_i)(\beta_{i,j}-\eta_i),}\\
\color{black}{( \zeta_j+ \zeta_i)\beta_{i,j},\quad \ \hskip 56pt
(\alpha_{i,j}+ \zeta_i-\rho_i-\eta_i)(\beta_{i,j}-\rho_{i}-\eta_i),}
\end{array}
\right\}$\ \small{$\substack{1\le i<j \le n}$}
}}

\smallskip

\noindent{\color{blue}{
$\left.
\begin{array}{l} 
\color{black}{(\alpha_{i,k}-\alpha_{i,j})(\alpha_{j,k}-\alpha_{i,j}),\hskip 23pt  
(\alpha_{i,k}+ \zeta_j-\beta_{i,j})(\beta_{j,k}-\beta_{i,j}),}\\
\color{black}{(\beta_{i,k}-\beta_{i,j})(\alpha_{j,k}+\zeta_i-\beta_{i,j}),  \hskip 5pt  
(\beta_{i,k}+\zeta_j-\alpha_{i,j})(\beta_{j,k}+\zeta_i-\alpha_{i,j}).}\end{array}
\right\}$\ \small{$\substack{1\le i<j<k \le n}$}
}}
\end{theorem}

Some isotropic subspaces of $H^1(M(\cC_n))$ are evident from this result. For instance, since $(\zeta_j+ \zeta_i)\beta_{i,j} \in \II_n$, the subspace
$\langle\zeta_j+ \zeta_i,\  \beta_{i,j}\rangle \subset H^1(M(\cC_n))$ is isotropic.
We use \Cref{prop:master} to exhibit other, less transparent, isotropic subspaces in $H^1(M(\cC_n))$. 
\Cref{tab:families} records a number of families of polynomial master functions for $\cC_n$, depending on $n$, and satisfying the 
hypotheses of the proposition. 
Each family yields an isotropic subspace, denoted $S_{i,j}$. 
For instance, the subspace of \Cref{ex:Sij} is $S=S_{5,2}$. 
Unless otherwise indicated, these subspaces have dimension $2$. 
Observe that the numbers $m_j$ of subspaces involving $j$ indices are $m_1=1$, $m_2=5$, $m_3=5$, and $m_4=2$. Set $m_j=0$ for $j>4$.
\begin{table}[ht]
\centering
\small
\begin{tabular}{@{}lll@{}}
\toprule
$n$ & polynomial master functions & subspace \\
\midrule
\ $\ge 1$ & $\{1,\ x_1,\ p_1,\ n_1\}$ & $S_{1,1}$ \ (dim 3)\\
\midrule
\ $\ge 2$ & $\{f_{12},\ g_{12},\ p_1n_2,\ n_1p_2\}$ & $S_{1,2}$ \ (dim 3)\\
  & $\{x_1,\ x_2,\ f_{12}\}$,\hskip 73pt $\{p_1,\ p_2,\ f_{12}\}$ & $S_{2,2},\ S_{3,2}$\\
  & $\{g_{12},\ x_1f_{12},\ p_1n_1\}$,\hskip 52pt $\{f_{12}g_{12},\ x_1p_2^2,\ x_2p_1^2\}$ & $S_{4,2},\ S_{5,2}$\\
\midrule
\ $\ge 3$ & $\{f_{12},\ f_{13},\ f_{23}\}$,\quad  & $S_{1,3}$,\\
  & $\{p_3f_{12},\ p_2f_{13},\ p_1f_{23}\}$ \hskip 41pt $\{f_{12}g_{13},\ g_{12}f_{13},\ p_1n_1f_{23}\}$ & $S_{2,3},\ S_{3,3}$\\
  & $\{x_1f_{23}g_{23},\ x_2f_{13}g_{13},\ x_3f_{12}g_{12}\}$,\ 
    $\{p_1^2f_{23}g_{23},\ p_2^2f_{13}g_{13},\ p_3^2f_{12}g_{12}\}$ & $S_{4,3},\ S_{5,3}$\\
\midrule
\ $\ge 4$ & $\{f_{12}f_{34},\ f_{13}f_{24},\ f_{23}f_{14}\}$ & $S_{1,4}$\\
  & $\{f_{12}g_{12}f_{34}g_{34},\ f_{13}g_{13}f_{24}g_{24},\ f_{23}g_{23}f_{14}g_{14}\}$ & $S_{2,4}$\\
\bottomrule
\end{tabular}

\medskip

\caption{Families of polynomial master functions for $\cC_n$.
}
\label{tab:families}
\end{table}

As noted in the previous section, an isotropic subspace of dimension at least two is contained in the first resonance variety. Consequently, the subspaces $S_{i,j}$ recorded in \Cref{tab:families}  
are in $R^1(\cC_n)$, provided $j\le n$. We exhibit additional subspaces contained in $R^1(\cC_n)$ using the action of the Weyl group $W_n$ on $T=(\C^\times)^n$. Denote the generators of $W_n=\Z_2\wr\Sigma_n$ by $\sigma_{i,j}$ (permuting coordinates $i$ and $j$) and $s_i$ (inverting coordinate $i$).

Let $\widetilde{W}_n=W_n \times \Z_2$ be the signed type C Weyl group, where $\Z_2$ acts on $T$ by the involution $\tau(\b{x})=-\b{x}$. 
The action of $\widetilde{W}_n$ on $T$ restricts to an action on $M(\cC_n)$ by self-homeomorphisms.
It follows that $\widetilde{W}_n$ acts on $H^1(M(\cC_n))$ by linear automorphisms, sending isotropic subspaces to 
isotropic subspaces and  taking $R^1(\cC_n)$ to itself, see \cite[Lemma 2.6]{MPPS}. Consequently, the action of $\widetilde{W}_n$ on the subspaces $S_{i,j}$ of \Cref{tab:families}
yields (numerous) additional isotropic subspaces in $H^1(M(\cC_n))$.

\begin{example} 
We illustrate these considerations using the subspace $S_{4,2}$ of \Cref{tab:families}, given in terms of the basis \eqref{eq:basis} of $H^1(M(\cC_n))$ by
\begin{align*}
S_{4,2}&=\bigl\langle\, \zeta_1+\alpha_{1,2}-\beta_{1,2},\ \rho_1+\eta_1-\beta_{1,2}\,\bigr\rangle.\\
\intertext{Inverting the second coordinate yields}
s_2^*(S_{4,2})&=\bigl\langle\, \zeta_1+\beta_{1,2}-\alpha_{1,2},\ \rho_1+\eta_1+\zeta_2-\alpha_{1,2}\,\bigr\rangle.\\
\intertext{Then permuting coordinates one and two gives}
\sigma_{1,2}^*(S_{4,2})&=\bigl\langle\, \zeta_2+\alpha_{1,2}-\beta_{1,2},\ \rho_2+\eta_2-\beta_{1,2}\,\bigr\rangle,\\
\sigma_{1,2}^*(s_2^*(S_{4,2}))&=\bigl\langle\, \zeta_2+\beta_{1,2}-\alpha_{1,2},\ \rho_2+\eta_2+\zeta_1-\alpha_{1,2}\,\bigr\rangle.
\end{align*}
It is readily checked that $s_1^*(S_{4,2})=\tau^*(S_{4,2})=S_{4,2}$, which implies that $\widetilde{W}_2\boldsymbol{\cdot} S_{4,2}$, the 
$\widetilde{W}_2$-orbit of $S_{4,2}$, consists of the four isotropic subspaces recorded above.

For general $n\ge 2$, permuting indices yields $4\binom{n}{2}$ subspaces in the orbit $\widetilde{W}_n\boldsymbol{\cdot} S_{4,2}$.
\end{example}

For the type C toric arrangement, our main result asserts that  
the $\widetilde{W}_n$-orbits of the subspaces $S_{i,j}$
comprise the entire first resonance variety.
Recall that $m_j$ denotes the number of subspaces 
involving $j$ indices 
specified in \Cref{tab:families}.
\begin{theorem} \label{thm:MainCn}
For each $n\ge 1$, 
the first resonance variety of the cohomology ring of the complement of the type {\rm C} toric arrangement in $(\C^\times)^n$ is $R^1(\cC_{n})=\cV_n$, where
\begin{equation} \label{eq:Vn}
\cV_n=\bigcup_{j=1}^{{}_{\phantom{j}}n_{\phantom{j}}} \bigcup_{i=1}^{m_j} \widetilde W_n \boldsymbol{\cdot} S_{i,j}. 
\end{equation}
\end{theorem}

This is a special case of \Cref{thm:Main} below, identifying the first resonance variety of any type C discriminantal toric arrangement. 

\section{Type C discriminantal toric arrangements} \label{sec:disc}
In this section, we discuss a number of features of type C discriminantal toric arrangements, 
including descriptions of the cohomology rings of their complements. 

The complement $M(\cC_n)$ of the type C toric arrangement may be realized as an orbit configuration space in the sense of Xicot\'encatl \cite{X}. If $\varGamma$ is a group acting freely on a space $X$, the orbit configuration space $\Conf_n^\varGamma(X)$ is the set of all $n$-tuples of points in $X$, no two of which lie in the same $\varGamma$-orbit,
\[
\Conf_n^\varGamma(X)=\bigl\{(x_1,\dots,x_n) \mid \varGamma\boldsymbol{\cdot} x_i \cap \varGamma\boldsymbol{\cdot} x_j=\emptyset\ \text{if}\ i \neq j\}.
\]
When $\varGamma$ is the trivial group, this is the classical configuration space $\Conf_n(X)$ of $n$ distinct ordered points in $X$.

Let $Q^\varGamma_k$ denote the union of $k$ distinct orbits in $X$, $\varGamma\boldsymbol{\cdot} x_1,\dots,\varGamma\boldsymbol{\cdot} x_k$. 
If $\varGamma$ is finite, the projection $\Conf_n^\varGamma(X) \to \Conf_k^\varGamma(X)$ forgetting the last $n-k$ coordinates is a fiber bundle, 
with fiber $\Conf_{n-k}^\varGamma(X\smallsetminus Q^\varGamma_k)$, 
generalizing the Fadell-Neuwirth bundle of configuration spaces, see \cite[Theorem 1.1.5]{X}.

The group $\varGamma=\Z_2$ acts freely on $X=\C^\times\smallsetminus\{1,-1\}$ by inversion, $x \mapsto x^{-1}$. From \eqref{eq:complement}, it is immediate that $M(\cC_n)=\Conf_n^\varGamma(X)$. Consequently, for each $k\le n$, projection onto the first $k$ coordinates yields a bundle $M(\cC_n)\to M(\cC_k)$. The fiber of this bundle,  $\Conf_{n-k}^\varGamma(X\smallsetminus Q^\varGamma_k)$, may itself be realized as the complement of a toric arrangment. For $\b{c}=(c_1^{},\dots,c_k^{})\in M(\cC_k)$, let $\cC_{n}^{k}(\b{c})$ be the toric arrangement in $(\C^\times)^{n-k}$, with coordinates $(x_{k+1},\dots,x_n)$, consisting of the hypertori
\begin{equation} \label{eq:CnkDef}
\begin{alignedat}{4}
  x_j^{} &= \pm 1 \ &&(k<j\le n), &x_j^{} &= x_i^{} \ &&(k<i<j\le n),  \\
  x_j^{} &= c_i^{\pm 1} \ &&(1\le i\le k,\ k<j\le n),\quad &x_i^{}x_j^{}&=1\ &&(k<i<j\le n). 
\end{alignedat}
\end{equation}
Then, with $\varGamma=\Z_2$, $X=\C^\times\smallsetminus\{1,-1\}$, and $Q^\varGamma_k=\{c_1^{},c_1^{-1},\dots,c_k^{},c_k^{-1}\}$, we have $M(\cC_{n}^{k}(\b{c}))=\Conf_{n-k}^\varGamma(X\smallsetminus Q^\varGamma_k)$. As the topology of $M(\cC_{n}^{k}(\b c))$ does not depend on $\b c\in M(\cC_k)$, we subsequently abbreviate $\cC_{n}^{k}=\cC_{n}^{k}(\b{c})$ and $M(\cC_{n}^{k})=M(\cC_{n}^{k}(\b c))$. 
Following \cite{SV}, we call $\cC_{n}^{k}$ a type C discriminantal toric arrangement. 

An iterated semidirect product of finitely generated free groups \[G=F_{n_r} \rtimes (F_{n_{r-1}} \rtimes \dots \rtimes (F_{n_2} \rtimes F_{n_1}))\] is said to be an {almost-direct product} if the action of the group $\rtimes_{i=1}^{j} F_{n_i}$ on $H_1(F_{n_k};\Z)$ is trivial
for each $j$ and $k$ with $1\le j<k \le r$. 

\begin{theorem} \label{thm:discproperties} Let $\cC_{n}^{k}$ be a type {\rm C} discriminantal toric arrangement.
\begin{enumerate}
\item[\rm{(1)}]  \label{item:discbundle} For each $m$, $k<m\le n$, the projection $M(\cC_{n}^{k}) \to M(\cC_{m}^{k})$ forgetting the last $n-m$ coordinates is a fiber bundle, with fiber $M(\cC_{n}^{m})$.
\item[\rm{(2)}]  \label{item:almost-direct} The fundamental group $G_{n}^{k}=\pi_1(M(\cC_{n}^{k}))$ is an almost-direct product of free groups, 
$G_{n}^{k}=F_{2n+1} \rtimes (F_{2n-1} \rtimes \cdots \rtimes (F_{2k+5} \rtimes F_{2k+3}))$.
\item[\rm{(3)}] \label{item:K(G,1)} The complement of $\cC_{n}^{k}$ is a $K(G_{n}^{k},1)$-space.
\end{enumerate}
\end{theorem}
\begin{proof}
(1)  Since $M(\cC_{n}^{k})=\Conf_{n-k}^\varGamma(X\smallsetminus Q^\varGamma_k)$, where $\varGamma=\Z_2$ acts by inversion on $X=\C^\times\smallsetminus\{1,-1\}$ and on $X\smallsetminus Q^\varGamma_k$, this follows from \cite[Theorem 1.1.5]{X}.

\smallskip

\noindent (2) Forgetting one coordinate at a time yields a tower of bundles analogous to \eqref{eq:bundle},
\begin{equation} \label{eq:discbundle}
M(\cC_{n}^{k}) \longrightarrow M(\cC_{n-1}^{k}) \longrightarrow \cdots \longrightarrow M(\cC_{k+2}^{k})\longrightarrow M(\cC_{k+1}^{k}).
\end{equation}
A straightforward check reveals that the bundle $M(\cC_{m}^{k})\to M(\cC_{m-1}^{k})$ may be realized as the pullback of the Fadell-Neuwirth bundle 
$\Conf_{2m+2}(\C)\to \Conf_{2m+1}(\C)$ along the map $f\colon M(\cC_{m-1}^{k}) \to \Conf_{2m+1}(\C)$ defined by 
\[f(x_{k+1}^{},\dots,x_{m-1}^{}) = (0,1,-1,c_1^{},c_1^{-1},\dots,c_k^{},c_k^{-1},x_{k+1}^{},x_{k+1}^{-1},\dots,x_{m-1}^{},x_{m-1}^{-1}),\]
where $\b{c}\in M(\cC_{k})$ (compare \cite[Theorem 2.1.2]{mono}). The bundle $M(\cC_{m}^{k})\to M(\cC_{m-1}^{k})$ has fiber $\C\smallsetminus\{2m+1\ \text{points}\}$ and admits a section since the Fadell-Neuwirth bundle has these properties.

On fundamental groups, these considerations yield a split, short exact sequence $1\to F_{2m+1} \to G_{m}^{k} \leftrightarrows G_{m-1}^{k}\to 1$ 
for each $m$, $k+1<m\le n$. Furthermore, the action of $G_{m-1}^{k}$ on $F_{2m+1}$ is by pure braid automorphisms (inherited from the Fadell-Neuwirth bundle), which are trivial in homology. The asserted almost-direct product structure of $G_{n}^{k}$ follows quickly from these considerations.

\smallskip

\noindent (3) Since the bundle $M(\cC_{n}^{k}) \to M(\cC_{n-1}^{k})$ has fiber $\C\smallsetminus\{2n+1\ \text{points}\}$ and admits a section, this may be established by an inductive argument using the long exact homotopy sequence of the bundle. 
\end{proof}

\begin{remark} \label{rem:betti}
Since $G_n^k=\rtimes_{j=k+1}^n F_{2j+1}$ is an almost-direct product of free groups and $M(\cC_n^k)$ is a $K(G_n^k,1)$-space, the Betti numbers of $M(\cC_n^k)$ satisfy
\[
\sum_{q=0}^{n-k} \dim H^q(M(\cC_n^k)) \cdot t^q = \prod_{j=k+1}^n\bigl(1+(2j+1)t\bigr),
\]
see, for instance, \cite{BD,almostdirect}. Consequently, 
$\dim H^*(M(\cC_n^k))=\prod_{j=k+1}^n(2+2j)$.
\end{remark}

For $k<q<n$, let $p_q\colon M(\cC^k_{q+1})\to M(\cC^k_{q})$ and $s_q\colon M(\cC^k_{q})\to M(\cC^k_{q+1})$ denote the bundle map and section of \eqref{eq:discbundle}. From (the proof of) \Cref{thm:discproperties} we obtain the following.

\begin{corollary} \label{cor:discsection}
For each $m$, $k<m\le n$, the fiber bundle $M(\cC_{n}^{k}) \to M(\cC_{m}^{k})$ admits a section.
\end{corollary}
\begin{proof}
In the notation established above, the bundle map $p\colon M(\cC_{n}^{k}) \to M(\cC_{m}^{k})$ may be expressed as $p=p_m\circ\cdots\circ p_{n-1}$, and $s=s_{n-1}\circ\cdots\circ s_m$ is a section.
\end{proof}

The fact that each bundle in the tower \eqref{eq:discbundle} is pulled back from a configuration space bundle implies that the arrangement $\cC_{n}^{k}$ is strictly supersolvable in the sense of \cite{BD} (see \cite[Remark 5.3.7]{BD}). Consequently, results of \cite{BCD} (see also \cite{almostdirect}) may be used to determine the cohomology ring of the $K(G_{n}^{k},1)$-space $M(\cC_{n}^{k})$. We record the result after establishing some notation.

For $\b{c}\in M(\cC_k)$, let $\iota_k\colon M(\cC_{n}^{k}) \to M(\cC_n)$, $\iota_k(\b{x})=(\b{c},\b{x})$, denote the inclusion of the fiber in the total space of the bundle $M(\cC_n)\to M(\cC_k)$. The map $\iota_k^*\colon H^1(M(\cC_{n})) \to H^1(M(\cC_{n}^{k}))$ annihilates the generators $\zeta_i,\rho_i,\eta_i$ $(1\le i\le k)$, $\alpha_{i,j},\beta_{i,j}$ $(1\le i<j\le k)$. The images of the remaining generators of $H^1(M(\cC_n))$ generate the ring $H^*(M(\cC_{n}^{k}))$ (see, for instance, \cite{BCD}). Abusing notation, we denote these generators 
by the same symbols as their preimages. In $H^1(M(\cC_{n}^{k}))$, these 
generators are
\[
\begin{aligned}
\zeta_i&=\dlog(x_i),\quad \rho_i=\dlog(x_i-1),\quad \eta_i=\dlog(x_i+1),\quad k<i\le n,\\
 \alpha_{i,j}&=\begin{cases} \dlog(x_j-c_i),& i\le k<j\le n\\ \dlog(x_j-x_i),&k<i<j\le n, \end{cases}
\quad \beta_{i,j}=\begin{cases} \dlog(c_ix_j-1),& i\le k<j\le n\\ \dlog(x_ix_j-1),&k<i<j\le n. \end{cases}
\end{aligned}
\]
Let
$\EE_{n}^{k}=\bigwedge[H^1(M(\cC_{n}^{k}))]$ be the exterior algebra 
generated by 
\begin{equation} \label{eq:nkgens}
\zeta_i,\ \rho_i,\ \eta_i\  (k< i \le n), \quad \alpha_{i,j},\ \beta_{i,j} \ (1\le i<j\le n).
\end{equation}
The methods of \cite{BCD} yield the following. We include a brief argument below.
\begin{theorem} \label{thm:cohoCnk}
The cohomology ring $H^*(M(\cC_{n}^{k})) \cong \EE_{n}^{k}/{\II_{n}^{k}}$ is isomorphic to the quotient of the exterior algebra $\EE_{n}^{k}$ by the ideal ${\II_{n}^{k}}$ generated
by

\smallskip

\noindent \hskip 8pt 
{\color{blue}{$\left.
\begin{array}{l}\color{black}{u\cdot v\ \text{for}\ u,v\in\{\zeta_j,\rho_j,\eta_j,\alpha_{1,j},\beta_{1,j},\dots,\alpha_{k,j},\beta_{k,j}\},} \end{array}\ \right\}$\ \small{$\substack{k < j \le n}$}}}

\smallskip

\noindent{\color{blue}{
$\left.
\begin{array}{l} 
\color{black}{(\zeta_j-\zeta_i)(\alpha_{i,j}-\zeta_i),\quad (\rho_j-\rho_i)(\alpha_{i,j}-\rho_i),\quad (\eta_j-\eta_i)(\alpha_{i,j}-\eta_i),}\\
\color{black}{(\rho_j+\zeta_i-\rho_i)(\beta_{i,j}-\rho_i),\hskip 9pt \quad (\eta_j+\zeta_i-\eta_i)(\beta_{i,j}-\eta_i),}\\
\color{black}{ 
(\zeta_j+\zeta_i)\beta_{i,j},\quad \ \hskip 56pt (\alpha_{i,j}+\zeta_i-\rho_i-\eta_i)(\beta_{i,j}-\rho_i-\eta_i),}
\end{array}
\right\}$\ \small{$\substack{k< i<j \le n}$}
}}

\smallskip

\noindent{\color{blue}{
$\left.
\begin{array}{l} 
\color{black}{(\beta_{i,m}-\beta_{i,j})(\alpha_{j,m}+\zeta_i-\beta_{i,j}),\  (\beta_{i,m}+\zeta_j-\alpha_{i,j})(\beta_{j,m}+\zeta_i-\alpha_{i,j}),}\\
\end{array}
\right\}$\ \small{$\substack{k<i<j<m\le n}$}
}}

\smallskip

\noindent{\color{blue}{
$\left.
\begin{array}{l}
\color{black}{(\beta_{i,m}-\beta_{i,j})(\alpha_{j,m}-\beta_{i,j}),\quad (\beta_{i,m}+\zeta_j-\alpha_{i,j})(\beta_{j,m}-\alpha_{i,j}),}\\
\end{array}
\right\}$\ \small{$\substack{1\le i\le k<j<m\le n}$}
}}

\smallskip

\noindent{\color{blue}{
$\left.
\begin{array}{l} 
\color{black}{(\alpha_{i,m}-\alpha_{i,j})(\alpha_{j,m}-\alpha_{i,j}), \quad (\alpha_{i,m}+\zeta_j-\beta_{i,j})(\beta_{j,m}-\beta_{i,j}).}\\
\end{array}
\right\}$\ \small{$\substack{1\le i<j<m\le n \textup{ and } k<j}$}
}}

\end{theorem}
\begin{proof}
Since, as noted above, $H^*(M(\cC_n^k))$ is generated in degree one and $\EE_{n}^{k}=\bigwedge[H^1(M(\cC_{n}^{k}))]$, there is a natural projection map $\varphi\colon \EE_{n}^{k} \to H^*(M(\cC_n^k))$. Recalling that $\EE_n=\bigwedge[H^1(M(\cC_{n}))]$, the inclusion-induced homomorphism $\iota_k^*\colon H^1(M(\cC_n))\to H^1(M(\cC_n^k))$ gives rise to a map on exterior algebras, which we denote by the same symbol, $\iota_k^*\colon \EE_n \to \EE_n^k$. Checking (on generators) that the ideal $\II_n^k$ may be expressed as $\II_n^k=\iota_k^*(\II_n)$, where $\II_n\subset\EE_n$ is the ideal of \Cref{thm:cohoCn}, we have $\varphi(\II_n^k)=0$. So the map $\varphi$ induces a surjective ring homomorphism $\bar\varphi\colon \EE_n^k/\II_n^k \to H^*(M(\cC_n^k))$, and $\dim \EE_{n}^{k}/\II_{n}^{k} \ge \dim H^*(M(\cC_n^k))=\prod_{j=k+1}^n(2+2j)$, see \Cref{rem:betti}.

For each $j$, $k<j\le n$, let $\b g_j=\{\zeta_j,\rho_j,\eta_j,\alpha_{1,j},\beta_{1,j},\dots,\alpha_{j-1,j},\beta_{j-1,j}\}$. For $u,v \in \b g_j$, the ideal $\II_n^k$ may be used to rewrite the product $u\cdot v$ in $\EE_{n}^{k}/\II_{n}^{k}$ as a linear combination of elements of the form $x\cdot y$, where $x \in \b g_r$, $y \in \b g_s$, and $k<r<s\le j$.
It follows that $\EE_{n}^{k}/\II_{n}^{k}$ is spanned by elements of the form $\upsilon_{k+1}\cdots\upsilon_n$, where $\upsilon_j\in \{1,\zeta_j,\rho_j,\eta_j,\alpha_{1,j},\beta_{1,j},\dots,\alpha_{j-1,j},\beta_{j-1,j}\}$, and $\dim \EE_{n}^{k}/\II_{n}^{k}
\le\prod_{j=k+1}^n(2+2j)$.

Since $\bar \varphi\colon \EE_n^k/\II_n^k \to H^*(M(\cC_n^k))$ is surjective and $\dim H^*(M(\mathcal{C}_{n}^{k}))
=\dim \EE_{n}^{k}/\II_{n}^{k}$, we conclude that $\bar\varphi$ is an isomorphism.
\end{proof}

\begin{remark} \label{rem:basis}
From the proof of \Cref{thm:cohoCnk}, the set 
\begin{equation} \label{eq:discbasis}
\bigl\{ \upsilon_{k+1}\cdot\upsilon_{k+2}\cdots\upsilon_{n-1}\cdot\upsilon_{n} \mid \upsilon_{j}  \in \{1,\zeta_j,\rho_j,\eta_j,\alpha_{1,j},\beta_{1,j},\dots,\alpha_{j-1,j},\beta_{j-1,j}\}\bigr\}
\end{equation}
is a monomial basis for $H^*(M(\cC_{n}^{k}))=H^*(G_{n}^{k})$. 
An analogous statement holds an arbitrary almost-direct product of free groups, see \cite[Remark 3.4]{almostdirect}.
\end{remark}

\section{Resonance of type C discriminantal toric arrangements} \label{sec:discres}
In this section, we formulate our main result, 
which, for each $n$ and $k$ satisfying 
$0\le k<n$, provides an 
explicit description of the first resonance variety of the type C discriminantal toric arrangement $\cC_{n}^k$. 

Fix $\b c=(c_1,\dots,c_k) \in M(\cC_k)$, and let $\cC_n^k$ denote the corresponding type C discriminantal toric arrangment, with complement 
$M(\cC_n^k)$, the fiber of the bundle $M(\cC_n)\to M(\cC_k)$.  
Viewing $\cC_n^k$ as a hypersurface arragement in $\C^{n-k}$, with coordinates $(x_{k+1},\dots,x_n)$, the hypersurfaces of $\cC_n^k$ are given by the vanishing of the polynomials $x_i$, $p_i=x_i-1$, $n_i=x_i+1$ $(k<i\le n)$, and 
\[
f_{i,j}=\begin{cases} x_j-c_i,& i\le k<j\le n,\\ x_j-x_i,&k<i<j\le n, \end{cases}
\qquad g_{i,j}=\begin{cases}c_ix_j-1,& i\le k<j\le n,\\ x_ix_j-1,&k<i<j\le n. \end{cases}
\]

Recall that $\iota_k\colon M(\cC_n^k) \to M(\cC_n)$ denotes the inclusion (the identity $M(\cC_n^0) \to M(\cC_n)$ when $k=0$). If $S \subset H^1(M(\cC_n))$ is an isotropic subspace, then by functoriality, $\iota_k^*(S) \subset H^1(M(\cC_n^k))$ is also isotropic. 
We exhibit isotropic subspaces of $H^1(M(\cC_n^k))$ using $\widetilde{W}_n$-orbits of the subspaces $S_{i,j}\subset H^1(M(\cC_n))$ of \Cref{tab:families}, where $m_j$ records the number of subspaces involving $j$ indices.

Define permutations $\kappa$, $\kappa_1$ (for $n\ge 2$), and $\kappa_{1,2}$ (for $n\ge 3$) by 
$\kappa(i)=n-i+1$,
\[
\kappa_1(i)=\begin{cases} 1, & i=1,\\ n-i+2, & 2\le i\le n,\end{cases}
\quad\text{and}\quad  
\kappa_{1,2}(i)=\begin{cases} i, & i\le 2,\\ n-i+3, & 3\le i\le n.\end{cases}
\]
Define  
\begin{equation}  \label{eq:k-families}
S^{n,k}_{i,j} = 
\begin{cases} \emptyset,&n-k<j,\\
\iota_k^*\bigl(\kappa^*(S_{i,j})\bigr), &n-k\ge j,\ 2\le j \le 4, \  1 \le i \le m_j.
\end{cases}
\end{equation}
We use the permutations $\kappa_1$ and $\kappa_{1,2}$ (as well as $\sigma_{1,2}=(1,2)$) to specify a number of additional isotropic subspaces of $H^1(M(\cC_n^k))$, namely,
\begin{equation}  \label{eq:more-k-families}
\begin{aligned}
&S^{n,k}_{m_j+i,j} = 
\begin{cases} \emptyset, &k=0\  \text{or}\ n-k<j\\
\iota_k^*\bigl(\kappa_1^*(S_{i,j+1})\bigr), &k\ge 1,\ n-k\ge j,\ 2\le j \le 3, \  1 \le i \le m_{j+1},
\end{cases}
\\
&S^{n,k}_{m_2+m_3+1,2} = \begin{cases} \emptyset, &k=0\ \text{or}\ n-k<2,\\
\iota_k^*\bigl(\kappa_1^*(\sigma_{1,2}^*(S_{3,3}))\bigr),&k\ge 1,\ n-k\ge 2,
\end{cases}
\\
&S^{n,k}_{m_2+m_3+1+i,2} = 
\begin{cases} \emptyset, &k\le 1\   \text{or}\ n-k<2,\\
\iota_k^*\bigl(\kappa_{1,2}^*(S_{i,4})\bigr),&k\ge 2,\ n-k\ge 2,\  1\le i \le m_4.
\end{cases}
\end{aligned}
\end{equation}
Note that $S_{3,3}$ yields two subspaces, 
namely $\iota_k^*\bigl(\kappa_1^*(S_{3,3})\bigr)$ and $\iota_k^*\bigl(\kappa_1^*(\sigma_{1,2}^*(S_{3,3}))\bigr)$. 

We specify one additional isotropic subspace of $H^1(M(\cC_n^k))$. For $k<q\le n$, set 
\begin{equation} \label{eq:1-more-k-family}
S_{1,1}^{n,k}=
\begin{cases}\langle \zeta_{q},\rho_{q},\eta_{q}\rangle,&k=0,\\
\langle \zeta_{q},\rho_{q},\eta_{q},\alpha_{1,q},\beta_{1,q},\dots \alpha_{k,q},\beta_{k,q}  \rangle,&k\ge 1.
\end{cases}
\end{equation}
Since $S_{1,1}=\langle \zeta_1,\rho_1,\eta_1\rangle$, $S_{2,2}=\langle \alpha_{1,2}-\zeta_1,\zeta_2-\zeta_1\rangle$, and $s_1^*(S_{2,2})=\langle \beta_{1,2},\zeta_2+\zeta_1\rangle$, this $(2k+3)$-dimensional  
subspace of $H^1(M(\cC_n^k))$ may
be expressed as
\begin{equation} \label{eq:big image}
S_{1,1}^{n,k}=\iota_k^*\Bigl(
\sigma_{1,q}^*(S_{1,1}) \cup \bigcup_{i=1}^k \sigma_{1,i}^*\bigl( \sigma_{2,q}^*\bigl(S_{2,2} \cup s_1^*(S_{2,2})\bigr)\bigr)\Bigr),
\end{equation}
where $\sigma_{1,1}$ is the identity permutation.

\begin{remark} \label{rem:k-master}
The isotropic subspaces recorded in 
\eqref{eq:k-families}--\eqref{eq:1-more-k-family}
may be realized as arising from families of master functions for $\cC_n^k$.  
For instance, the subspace $S^{n,k}_{1,1}$ of \eqref{eq:1-more-k-family} 
may be realized as arising from the family of one variable $\cC_n^k$
master functions
$\{1,x_{q}, p_{q},n_{q},f_{1,q},g_{1,q},\dots, f_{k,q},g_{k,q}\}$.

The subspaces of \eqref{eq:k-families} and \eqref{eq:more-k-families} correspond to
restrictions to $M(\cC_n^k)$ of families of master functions for $\cC_n$. 
To illustrate, for $n-k\ge 4$, 
let $p=n-3$, $q=n-2$, and $r=n-1$, and 
consider the family of $\cC_n$ master functions
\[
\mathcal{F}=\mathcal{F}_{p,q,r,n}=\{f_{p,q}f_{r,n},\ f_{p,r}f_{q,n},\ f_{q,r}f_{p,n}\},
\] 
obtained from the family $\mathcal{F}_{1,2,3,4}$ of \Cref{tab:families} using the permutation $\kappa$ (as well as $f_{q,p}=-f_{p,q}$). 
Since $k<p$, $\mathcal{F}$ is a family of $\cC_n^k$ master functions, yielding the subspace $\iota_k^*\bigl(\kappa^*(S_{1,4})\bigr)$ of 
$H^1(M(\cC_n^k))$. 
Using the permutations $\kappa_1$ and $\kappa_{1,2}$ in place of $\kappa$, and noting that the restriction of $f_{1,2}$ to $M(\cC_n^k)$ is constant, we obtain families  
of $\cC_n^k$ master functions
\[
\mathcal{F}^1=\{f_{1,q}f_{r,n},\ f_{1,r}f_{q,n},\ f_{1,n}f_{q,r}\} \quad \text{and} \quad 
\mathcal{F}^{1,2}=\{f_{r,n},\ f_{1,r}f_{2,n},\ f_{2,r}f_{1,n}\},
\] 
yielding the subspaces $\iota_k^*\bigl(\kappa_1^*(S_{1,4})\bigr)$ and 
$\iota_k^*\bigl(\kappa_{1,2}^*(S_{1,4})\bigr)$ of $H^1(M(\cC_n^k))$. 

In \eqref{eq:more-k-families}, the shifts in subscripts, such as 
$S^{n,k}_{m_2+1,2}=\iota_k^*\bigl(\kappa_1^*(S_{1,3})\bigr)$ (for $k\ge 1$), ensure that the subspace $S^{n,k}_{i,j}$ involves $j$ indices.
In other words, a family of $\cC_n^k$ master functions yielding $S^{n,k}_{i,j}$ involves polynomials in $j$ variables.
\end{remark}

If $m_q^{n,k}$ denotes the cardinality of the set $\{S^{n,k}_{i,j} \mid j=q\ \text{and}\ S^{n,k}_{i,j}\neq\emptyset\}$, we have 
\begin{equation} \label{eq:mk}
\begin{array}{lll}
m^{n,k}_1=1,\  &m^{n,k}_2=\begin{cases}0,&n-k<2,\\5,&n\ge 2, k=0,\\11,&n\ge 3, k=1,\\13,&n\ge 4, k\ge 2,\end{cases}\  
&m^{n,k}_3=\begin{cases}0,&n-k<3,\\5&n\ge 3, k=0,\\7&n\ge 4, k\ge 1,\end{cases}\\ 
&m^{n,k}_4=\begin{cases}0,\phantom{3}&n-k<4,\\2,&n-k\ge 4,\end{cases}
& m^{n,k}_q=0\  \text{for}\ q\ge5.
\end{array}
\end{equation}

The action of the signed Weyl group $\widetilde{W}_n$ on $H^*(M(\cC_n))$, the cohomology of the complement of the type C toric arrangement, utilized in \Cref{sec:Cres} restricts to an action of $\widetilde{W}_{n-k}$ on $H^*(M(\cC_n^k))$. Additionally, for $\b{c}=(c_1,\dots,c_k)\in M(\cC_k)$, the Weyl group $W_k$ acts on the discriminantal arrangement $\cC_n^k=\cC_n^k(\b{c})$ of \eqref{eq:CnkDef} by permuting and inverting the points $c_1,\dots,c_k$ (and their inverses). This gives rise to an action of $W_k$ on $H^*(M(\cC_n^k))$, permuting the basis elements recorded in \Cref{rem:basis}. 
Writing $\beta_{i,j}=\dlog(c_ix_j-1)=\dlog(x_j-c_i^{-1})$ for $i\le k<j\le n$, the element $w\in W_k$ acts on the generating set \eqref{eq:nkgens} by sending
$\dlog(x_j-c)$ to $\dlog(x_j-w(c))$, and fixing the generators $\zeta_i,\rho_i,\eta_i$ ($k<i\le n$) and $\alpha_{i,j},\beta_{i,j}$ ($k<i<j\le n$). 
Checking that these actions of $W_k$ and $\widetilde{W}_{n-k}$ commute, we obtain an action of
\[
\widetilde W_n^k=W_k\times \widetilde{W}_{n-k}=W_k\times W_{n-k}\times\Z_2
\]
on $H^*(M(\cC_n^k))$ by automorphisms, taking isotropic subspaces to isotropic subspaces.
When $k=0$, this is the action of $\widetilde W_n$ on $H^*(M(\cC_n))$ considered in \Cref{sec:Cres}.

Our main result asserts that  
the $\widetilde{W}_n^k$-orbits of the subspaces $S_{i,j}^{n,k}$ delineated in \eqref{eq:k-families}--\eqref{eq:1-more-k-family}
comprise the entire first resonance variety $R^1(\cC_n^k)$.
Recall that $m_j^{n,k}$ denotes the number of subspaces $S_{i,j}^{n,k}\neq\emptyset$ 
involving $j$ indices, see \eqref{eq:mk}. 

\begin{theorem} \label{thm:Main}
For each $k$, $0 \le k < n$, 
the first resonance variety of the cohomology ring of the complement of the type {\rm C} discriminantal toric arrangement in $(\C^\times)^{n-k}$ is $R^1(\cC_{n}^{k})=\cV_{n}^{k}$, where
\begin{equation} \label{eq:Vnk}
\cV_{n}^{k}=
\bigcup_{j=1}^{{}_{\phantom{j}}^{\phantom{k}}n-k_{\phantom{j}}^{\phantom{k}}}
\bigcup_{i=1}^{\ \, m^{n,k}_j} \widetilde{W}_n^k\boldsymbol\cdot S^{n,k}_{i,j}.
\end{equation}
\end{theorem}

Recall the corollary of this result stated in the introduction.

\begin{corollary} \label{cor:corank2}
The corank of $G_{n}^{k}=\pi_1(M(\cC_{n}^{k}))$, the fundamental group of the complement of the type {\rm{C}} discriminantal toric arrangement $\cC_{n}^{k}$, 
is equal to $2k+3$.
\end{corollary}
\begin{proof}
From \Cref{thm:discproperties}\,(1), there is a fiber bundle $M(\cC_{n}^{k}) \to M(\cC_{k+1}^{k})$. Since $M(\cC_{k+1}^{k})=\C\smallsetminus\{2k+3\ \text{points}\}$, on fundamental groups this yields a surjection of $G_{n}^{k}$
onto $F_{2k+3}$. Thus, $\mathrm{corank}(G_{n}^{k})\ge 2k+3$.

Since $M(\cC_{n}^{k})$ is a $K(G_{n}^{k},1)$-space by \Cref{thm:discproperties}\,(3), we have 
$H^*(M(\cC_{n}^{k}))=H^*(G_{n}^{k})$ and $R^1(\cC_{n}^{k})=R^1(H^*(G_{n}^{k}))$. 
In light of \Cref{thm:Main}, the reverse inequality, $\mathrm{corank}(G_{n}^{k})\le 2k+3$, then follows from \cite[Corollary 3.8]{CFR}.
\end{proof}

\begin{remark} \label{rem:k=0}
When $k=0$, the groups $\widetilde{W}_n^0$ and $\widetilde{W}_n$ coincide, and the map $\iota_0\colon M(\cC_n^0)\to M(\cC_n)$ is the identity. 
In this instance, the (only) subspaces appearing in \eqref{eq:Vnk}  of \Cref{thm:Main} arise from \eqref{eq:k-families} and \eqref{eq:1-more-k-family}, and we consequently have $m_j^{n,0}=m_j$ for each $j$. 
Each subspace $S_{i,j}^{n,0}=\kappa^*(S_{i,j})$ of \eqref{eq:k-families} is in the $\widetilde{W}_n$-orbit of $S_{i,j}$, and the 
subspace $S^{n,k}_{1,1}$ of \eqref{eq:1-more-k-family} is $S^{n,0}_{1,1}=\langle \zeta_q,\rho_q,\eta_q\rangle=\sigma_{1,q}^*(S_{1,1})$. 
It follows that the varieties $\cV_n^0$ and $\cV_n$ of Theorems \ref{thm:Main} and \ref{thm:MainCn} coincide, so
\Cref{thm:Main} is a restatement of \Cref{thm:MainCn} in the case $k=0$. In this instance, \Cref{cor:corank2} shows that the corank of $\pi_1(M(\cC_n))$, the fundamental group 
of the complement of the type C toric arrangement $\cC_n$, is equal to three.
\end{remark}

In general, the variety $\cV_n^k$ of \Cref{thm:Main} may be described in terms of the variety $\cV_n$ of \Cref{thm:MainCn} as follows.

\begin{proposition} \label{prop:iVn}
For each $k$, $0\le k<n$, we have $\cV_n^k=\iota_k^*(\cV_n)$.
\end{proposition}
\begin{proof}
Denote the generators of $\widetilde{W}_n^k$ by 
$\widehat{\sigma}_{i,j}$, $\widehat{s}_i$, and $\widehat{\tau}$, reserving $\sigma_{i,j}$, $s_i$, and $\tau$ for the generators of $\widetilde{W}_n$. Via the correspondence $\widehat\gamma\mapsto\gamma$ on generators, $\widetilde{W}_n^k$ may be viewed as a subgroup of $\widetilde{W}_n$. For each generator $\widehat{\gamma}$ of $\widetilde{W}_n^k$, it is readily checked that $\widehat{\gamma}^*\circ\iota_k^*=\iota_k^*\circ \gamma^*$. 
Since each of the subspaces $S^{n,k}_{i,j}$, whose $\widetilde{W}_n^k$-orbits comprise $\cV_n^k$, is of the form $S^{n,k}_{i,j}=\iota_k^*(S)$ for a union $S$ of components of $\cV_n$ (see \eqref{eq:k-families}--\eqref{eq:big image} and \eqref{eq:Vnk}),  this implies that $\cV_n^k \subseteq \iota_k^*(\cV_n)$.

For the reverse containment, $\iota_k^*(\cV_n) \subseteq \cV_n^k$, it is enough to show that $\iota_k^*(S)\subseteq\cV_n^k$ for each component $S$ of $\cV_n$. From \eqref{eq:Vn}, there is a subspace $S_{i,j}$ of \Cref{tab:families} and an element $w\in\widetilde{W}_n$ so that $S=w^*(S_{i,j})$.
Write $w=\pi \circ \gamma$, where $\pi\in\Sigma_n$ permutes coordinates and $\gamma$ is a product of the involutions $s_i$ and $\tau$. If $\widehat\gamma$ denotes the element of  $\widetilde W_n^k$ corresponding to $\gamma$, we have
\[
\iota_k^*(S)=\iota_k^*(w^*(S_{i,j}))=\iota_k^*\bigl(\gamma^*(\pi^*(S_{i,j}))\bigr)=\widehat{\gamma}^*\bigl(\iota_k^*(\pi^*(S_{i,j}))\bigr).
\]
Since $\cV_n^k$ is $\widetilde W_n^k$-invariant, it suffices to show that $\iota_k^*(\pi^*(S_{i,j}))\subseteq\cV_n^k$. 

The subspace $\pi^*(S_{i,j})$ involves $j\le 4$ indices. Let $q$ denote the number of these indices that are at most $k$. 
If $j-q \le 1$, then $\iota_k^*(\pi^*(S_{i,j}))$ is contained in the $\widetilde{W}_n^k$-orbit of $S^k_{1,1}$. Otherwise, we have $q \le 2$. 
If $q=0$, then $\iota_k^*(\pi^*(S_{i,j}))$ is in the $\widetilde{W}_n^k$-orbit of the subspace $\iota_k^*(\kappa^*(S_{i,j}))$ of \eqref{eq:k-families}. 

If $q=1$ or $q=2$, we use the symmetries of the subspaces of \Cref{tab:families}.
The subspaces $S_{i,3}$ with $i\neq 3$ and all subspaces $S_{i,4}$ are invariant under all permutations of their indices, while $S_{3,3}$ is invariant under $\sigma_{2,3}$.
Hence we may assume that the $q$ indices above that are at most $k$ are the index $1$ if $q=1$, and the indices $1,2$ if $q=2$, 
with the exception that when $q=1$ and $S_{i,j}=S_{3,3}$, this index may also be $2$. 
Since $\kappa_1$ fixes $1$ and $\kappa_{1,2}$ fixes $1$ and $2$, it follows that $\iota_k^*(\pi^*(S_{i,j}))$ is in the $\widetilde{W}_n^k$-orbit of $\iota_k^*(\kappa_1^*(S_{i,j}))$ if $q=1$, and is in the $\widetilde{W}_n^k$-orbit of $\iota_k^*(\kappa_{1,2}^*(S_{i,j}))$ if $q=2$ (and $j=4$). 
In the exceptional case $S_{i,j}=S_{3,3}$ with $q=1$ and index $2$, $\iota_k^*(\pi^*(S_{i,j}))$ is in the $\widetilde{W}_n^k$-orbit of $\iota_k^*(\kappa_1^*(\sigma_{1,2}^*(S_{3,3})))$.
These are the subspaces of \eqref{eq:more-k-families}.
\end{proof}

The remainder of the paper is devoted to the proof of \Cref{thm:Main}.
In light of \Cref{rem:k-master}, the containment $\cV_n^k \subseteq R^1(\cC_n^k)$ follows from \Cref{prop:master}. The reverse containment, $R^1(\cC_n^k) \subseteq \cV_n^k$, is established by 
induction on $\ell=n-k$. The case $\ell=1$ is straightforward. Here, we have $M(\cC_n^{n-1})=\C\smallsetminus\{2n+1\ \text{points}\}$, and $R^1(\cC_n^{n-1})=H^1(M(\cC_n^{n-1}))=S_{1,1}^{n,n-1}$, as asserted in \Cref{thm:Main} in the case $k=n-1$.  The case $\ell=2$ of rank two type C discriminantal toric arrangements is discussed in detail in Sections \ref{sec:rank2} and \ref{sec:rank2proof}. The general inductive step, 
assuming the rank two case, is carried out next.

\section{Proof of the main theorem}\label{sec:proof}
We show that $R^1(\cC_n^k) = \cV_n^k$ by induction on $\ell=n-k$. As noted above, this holds in the case $\ell=1$. In this section, we carry out the general inductive step, assuming the result holds for $\ell = 2$.
So we fix $k,n$ with $k<n-2$ and assume inductively that $R^1(\cC_n^{q}) = \cV_n^{q}$ for $k<q<n$. It suffices to show that $R^1(\cC_n^k) \subseteq \cV_n^k$.

By \Cref{thm:discproperties}\,(1), the projection, $(x_{k+1},x_{k+2},\dots,x_n)\mapsto x_{k+1}$, yields a fiber bundle $M(\cC^k_n)\to M(\cC^{k}_{k+1})$, with fiber $M(\cC^{k+1}_n)$. Let $j\colon  M(\cC^{k+1}_n)  \to M(\cC^{k}_n)$ be the inclusion of the fiber. Explicitly, $j(x_{k+2},\dots,x_n)=(c_{k+1},x_{k+2},\dots,x_n)$, where $c_{k+1}\in M(\cC^{k}_{k+1})=\C\smallsetminus\{2k+3\ \text{points}\}$.  
The induced homomorphism $j^*\colon H^*(M(\cC^{k}_n)) \to H^*(M(\cC^{k+1}_n))$ is surjective, as it annihilates the generators $\zeta_{k+1},\rho_{k+1},\eta_{k+1}$, and $\alpha_{i,k+1},\beta_{i,k+1}$ $(1\le i\le k)$, while sending the remaining generators of $H^*(M(\cC^{k}_n))$ to the generators of $H^*(M(\cC^{k+1}_n))$.

Let $\sK=\ker\bigl(j^*\colon H^*(M(\cC^{k}_n)) \to H^*(M(\cC^{k+1}_n))\bigr)$. 
Since $j^*$ is a homomorphism of graded algebras, $\sK$ is a graded ideal, $\sK=\bigoplus_q \sK^q$, where $\sK^q=\sK \cap H^q(M(\cC^{k}_n))$.
Comparing the bases  \eqref{eq:discbasis} of $H^*(M(\cC^{k}_n))$ and $H^*(M(\cC^{k+1}_n))$
from \Cref{rem:basis}, the set of monomials $\B_K^q=\{\upsilon_{k+1}\cdots\upsilon_n \mid \upsilon_{k+1}\neq 1\}\cap H^q(M(\cC^{k}_n))$ is a basis for $\sK^q$ for each $q$. 
Thus, $\sK$ is the ideal in $H^*(M(\cC^{k}_n))$ generated by
\[
\sK^1=\langle \zeta_{k+1},\rho_{k+1},\eta_{k+1},\alpha_{1,k+1},\beta_{1,k+1},\dots,\alpha_{k,k+1},\beta_{k,k+1}\rangle=\widehat \sigma_{k+1,n}^{\,*}(S_{1,1}^{n,k}),
\]
see \eqref{eq:1-more-k-family}. Observe that $\sK^1\cdot \sK=0$, since the subspace $\sK^1\subset H^*(M(\cC^{k}_n))$ is isotropic.

Write $\sA=H^*(M(\cC_{n}^{k}))$ and $\bar \sA=H^*(M(\cC_{n}^{k+1}))$.
If $u\in \sK^1$ and $a, a'\in \sA$ are lifts of $\bar a\in\bar \sA$, satisfying $\bar a=j^*(a)=j^*(a')$, then $u\cdot a=u\cdot a'$ since $\sK^1 \cdot \sK=0$. 
Consequently, the map
\begin{equation}\label{eq:pf-K}
\sK^1 \otimes \bar \sA^{q-1} \to \sK^q, \quad u \otimes \bar a \mapsto u \cdot a,
\end{equation}
is well defined. Moreover it is an isomorphism, since it bijectively maps the basis $\{u\otimes \bar a \mid u\in\B_\sK^1,\bar a \in \bar\B^{q-1}\}$ of $\sK^1 \otimes \bar \sA^{q-1}$ onto the basis $\B_\sK^q$ of $\sK^q$, where $\bar\B^{q-1}$ is the basis of $\bar \sA^{q-1}$ obtained from \Cref{rem:basis}.

Let $\omega \in \sA^1$ and set $\bar\omega=j^*(\omega)$. Since $j^*$ is surjective and $\sK\subset \sA$ is an ideal, there is a short exact sequence of cochain complexes 
\[
0 \to (\sK, \sd^\omega_\sK) \to (\sA, \sd^\omega) \to (\bar \sA,  \sd^{\bar\omega} ) \to 0,
\]
where, for instance, $\sd^\omega$ is multiplication by $\omega$ as in \eqref{eq:aomoto}, and 
$\sd^\omega_\sK$ denotes the restriction of this differential to $\sK$. For $\omega\neq 0$, we have $H^0(\sA,\sd^\omega)=0$, and the corresponding long exact cohomology sequence is
\begin{equation*} \label{eq:les}
0 \to H^0(\bar \sA, \sd^{\bar \omega}) \to H^1(\sK, \sd^\omega_\sK) \to H^1(\sA, \sd^\omega) \xrightarrow{j^*} H^1(\bar \sA,\sd^{\bar \omega}) \xrightarrow{\delta} H^2(\sK,\sd^\omega_\sK) \to\dots 
\end{equation*}
The connecting homomorphism $\delta\colon H^1(\bar \sA,\sd^{\bar \omega}) \to H^2(\sK,\sd^\omega_\sK)$ is given by $\delta[\bar\gamma]=[\omega\cdot\gamma]$, where $j^*(\gamma)=\bar\gamma$, that is, $\gamma$ is a lift of $\bar\gamma$.

If $\bar\omega\neq 0$, then $H^0(\bar \sA, \sd^{\bar \omega})=0$. Additionally, if $x\in\sK^1$ and $\omega\cdot x=-x\cdot\omega=0$, then \eqref{eq:pf-K} yields $x\otimes\bar\omega=0$, so $x=0$. This gives $H^1(\sK,\sd^\omega_\sK)=0$, and the above long exact sequence 
reduces to $0\to H^1(\sA, \sd^\omega) \xrightarrow{j^*} H^1(\bar \sA,\sd^{\bar \omega}) \xrightarrow{\delta} H^2(\sK,\sd^\omega_\sK) \to \dots$ It follows that $H^1(\bar \sA,\sd^{\bar \omega})\neq 0$ and $H^1(\sA, \sd^\omega)\cong \ker(\delta)$. This may be phrased as
\begin{equation} \label{eq:pf-LESr}
\omega \in R^1(\cC_{n}^{k})\ \text{and}\ \bar\omega\neq 0 \quad \implies \quad 
\bar\omega \in R^1(\cC_{n}^{k+1}) \ \text{and}\ \ker(\delta)\neq 0.
\end{equation}

By the inductive hypothesis, $R^1(\cC_n^{k+1})=\cV_n^{k+1}$ is a union of isotropic, linear subspaces in $\bar\sA^{1}$, pairwise meeting only at $0$.
It follows that for $0\neq \bar \omega \in V \in \cV_{n}^{k+1}$,
\begin{equation}\label{eq:pf-kernel}
\ker(\sd^{\bar \omega})=V\quad \text{and}\quad H^1(\bar \sA,\sd^{\bar\omega})=V/ \langle \bar\omega\rangle.
\end{equation}
Indeed, $V \subseteq \ker(\sd^{\bar \omega})$, since $V$ is isotropic.
Conversely, for $\bar \gamma \in \ker(\sd^{\bar \omega})\smallsetminus \langle \bar \omega\rangle$, the plane $\langle \bar \omega, \bar \gamma \rangle$ is isotropic, so is contained in $R^1(\cC_n^{k+1})$.
Since $\bar \omega \in V$, $\langle \bar \omega, \bar \gamma \rangle \subseteq V$. 
Thus $\bar \gamma \in V$.

\begin{lemma}\label{lem:pf-lift}
Let $\omega \in R^1(\cC_{n}^{k})$ with $\bar \omega \neq 0$. If $\bar \omega \in j^*(W)$ for an isotropic subspace $W \subseteq \sA^1$, then $\omega \in W$.
\end{lemma}
\begin{proof}
    Choose $z \in W$ with $j^*(z)=\bar \omega$, and let $u=\omega - z \in \sK^1$.
    Since $\omega\in R^1(\cC_{n}^{k})$, \eqref{eq:pf-LESr} gives a nonzero class in $\ker(\delta) \subseteq H^1(\bar \sA, \sd^{\bar \omega})$.
    By \eqref{eq:pf-kernel}, it is represented by some $\bar\nu\in V$, 
    with $\bar\nu \notin \langle\bar\omega\rangle$ 
    since the class is nonzero. 
    Choose a lift $\nu$ of $\bar \nu$ in $W$.
    Since $W$ is isotropic, $\omega \cdot \nu=z\cdot \nu+u\cdot\nu=u\cdot\nu$, so $\delta[\bar \nu]=[u \cdot \nu]$.
     As $\delta[\bar\nu]=0$, we have $u \cdot \nu=\omega \cdot x=-x\cdot\omega$ for some $x \in \sK^1$. 
    The isomorphism of \eqref{eq:pf-K} then yields $u\otimes \bar \nu=-x\otimes \bar \omega$. 
    Since $\bar \nu$ and $\bar \omega$ are linearly independent, there is a linear functional $\psi \colon \bar \sA^1 \to \C$ with $\psi(\bar \nu)=1$ and $\psi(\bar \omega)=0$. 
    Applying $\mathrm{1}_{\sK^1} \otimes \psi \colon \sK^1 \otimes \bar \sA^1 \to \sK^1$ to $u \otimes \bar \nu=-x\otimes \bar \omega$ gives $u=0$. Therefore $\omega=z \in W$.
\end{proof}

We now complete the inductive step in the proof of \Cref{thm:Main}. Let $\omega \in R^1(\cC_{n}^{k})$ be a nonzero element, with $\bar\omega=j^*(\omega)$ as above. We show that $\omega\in\cV^k_n$.

If $\bar\omega=0$, then $\omega\in \sK^1=\widehat\sigma_{k+1,n}^{\,*}(S_{1,1}^{n,k})$,
which is a component of $\cV^k_n$.

Assume that $\bar\omega\neq 0$. Then by \eqref{eq:pf-LESr} and the inductive hypothesis, $\bar\omega \in V$ for some  component $V$ of $\cV_{n}^{k+1}=R^1(\cC_{n}^{k+1})$. From \eqref{eq:k-families}--\eqref{eq:1-more-k-family}, either $V=\iota_{k+1}^*(S)$ for some component $S$ of $\cV_n$, or $V=\widehat \sigma_{l,n}^{\,*}(S_{1,1}^{n,k+1})$ for some $l\ge k+2$.

First, 
assume $\bar\omega$ is in a component of the form $V=\iota_{k+1}^*(S)$. From the relationship 
\begin{center}
\begin{tikzcd}
    M(\cC_n^{k+1}) \arrow[rr, "j"] \arrow[swap, dr, "\iota_{k+1}"] & & M(\cC_n^k) \arrow[dl, "\iota_k"] \\
    & M(\cC_n^{}) 
\end{tikzcd}
\end{center}
among inclusion maps, we have $\iota_{k+1}^*=j^*\circ \iota_k^*$. Consequently, $V=j^*(W)$, where $W=\iota_k^*(S)$.  
Since $W$ is isotropic, we have $\omega \in W$ by \Cref{lem:pf-lift}. Since
$W$ is a component of $\cV_{n}^{k}$, we conclude that $\omega\in\cV_{n}^{k}$.

Next, assume $\bar\omega$ is in a component of the form $V=\widehat \sigma_{l,n}^{\,*}(S_{1,1}^{n,k+1})$ for some $l\ge k+2$.
Applying the automorphism $\widehat \sigma_{k+2,l}^{\,*}$, we may assume that $l=k+2$. Since $\omega\in R^1(\cC_{n}^{k})$, there exists $\gamma\in \sA^1$ with $\omega\cdot \gamma=0$ and $\gamma \notin \langle \omega\rangle$. 
If $\bar \gamma=c\bar\omega$, then $0 \neq \gamma-c\omega \in K^1$ and $\omega (\gamma-c\omega)=0$, contradicting the fact that $H^1(\sK,\sd^\omega_\sK)=0$ noted prior to \eqref{eq:pf-LESr}. Hence,  $\bar \gamma \notin \langle\bar \omega\rangle$. Since
$\bar\omega\cdot\bar\gamma=j^*(\omega\cdot \gamma)=0$, \eqref{eq:pf-kernel} gives $\bar\gamma \in V$.

Let $p\colon M(\cC_n^k)\to M(\cC_{k+2}^k)$, $p(x_{k+1},\dots,x_n)=(x_{k+1},x_{k+2})$, be the fiber bundle of \Cref{thm:discproperties}\,(1). 
Since this bundle admits a section by \Cref{cor:discsection}, the homomorphism 
$p^*\colon H^*(M(\cC_{k+2}^k))\to H^*(M(\cC_{n}^k))=\sA$ is injective.  
From the previous paragraph, we have 
$\omega=p^*(\omega')$ and $\gamma=p^*(\gamma')$ for some $\omega',\gamma'\in H^1(M(\cC_{k+2}^k))$. 
Consequently, $\omega'\cdot\gamma'=0$ and $\omega'\in R^1(\cC_{k+2}^k)$. If $R^1(\cC_{k+2}^k)=\cV_{k+2}^k$ as we are assuming, then $\omega'$ is an element of a 
component $V'$ of $\cV_{k+2}^k$, which lies in the $\widetilde{W}_{k+2}^k$-orbit of a subspace $S^{k+2,k}_{i,j}$ of \eqref{eq:k-families} or \eqref{eq:more-k-families}. 
Permuting coordinates $(x_{k+1},x_{k+2})$ and $(x_{n-1},x_n)$, 
$p^*(V')$ lies in the $\widetilde{W}_{n}^k$-orbit of $S^{n,k}_{i,j}$, so is a component of $\cV^k_n$. 
Therefore, $\omega=p^*(\omega') \in \cV_n^k$.

Since this finishes the induction, we have $R^1(\cC_{n}^k)=\cV_{n}^k$ for arbitrary $n > k\ge 0$ provided $R^1(\cC_{k+2}^k)=\cV_{k+2}^k$. The latter equality is the subject of the next two sections.

\section{Rank two type C discriminantal toric arrangements} \label{sec:rank2}
In this section and \Cref{sec:rank2proof} below, we discuss and prove 
our main result \Cref{thm:Main} for the type C discriminantal toric arrangement $\cC_n^{n-2}$ in $(\C^\times)^2\subset\C^2$, with coordinates $x,y$. In this notation, 
for $\b{c}=(c_1,\dots,c_{n-2})\in M(\cC_{n-2})$ a point in the complement of the arrangement $\cC_{n-2}$, 
the complement of $\cC_n^{n-2}$ may be expressed as 
$M(\cC_n^{n-2})=\C^2\smallsetminus V(f)$, where
\begin{equation*} \label{eq:dpoly}
f(x,y)= xy(y-x)(xy-1)(x^2-1)(y^2-1)\prod_{i=1}^{n-2}[(x-c_i)(c_ix-1)(y-c_i)(c_iy-1).
\end{equation*}

We first consider the Schechtman-Varchenko discriminantal arrangement $\A_m^{m-2}$ in $\C^2$, defined by the polynomial 
$(y-x) \prod_{i=1}^m[(x-a_i)(y-a_i)]$,
where $a_1,\dots,a_m$ are distinct complex numbers. Write $\lambda_i=\dlog(x-a_i)$, $\mu_i=\dlog(y-a_i)$, and $\alpha=\dlog(y-x)$. 
The cohomology ring of the complement $M(\A_m^{m-2})$, isomorphic to the Orlik-Solomon algebra of $\A_m^{m-2}$ 
\cite{OT}, has generators $\lambda_1,\mu_1,\dots,\lambda_m,\mu_m,\alpha$, and 
relations $\lambda_i\cdot\lambda_j, \mu_i\cdot\mu_j$ ($1\le i<j\le m$), and $(\lambda_i-\alpha)(\mu_i-\alpha)$ ($1\le i\le m$).

By \Cref{prop:master}, the families of master functions $\{1,x-a_1,\dots,x-a_m\}$, $\{1,y-a_1,\dots,y-a_m\}$, $\{x-a_i,y-a_i,y-x\}$ ($1\le i\le m$), 
and 
\[
\{(x-a_i)(y-a_j),(x-a_j)(y-a_i),y-x\}\ (1\le i<j\le m) 
\]
yield isotropic subspaces $L_v,L_h,L_i, L_{i,j}$ of $H^1(M(\A_m^{m-2}))$, with $\dim L_v=\dim L_h=m$ and $\dim L_i=\dim L_{i,j}=2$. These comprise the 
resonance variety $R^1(\A_m^{m-2})$. 

\begin{proposition} \label{thm:SVr2}
The first resonance variety of the cohomology ring of the complement of the arrangement $\A_m^{m-2}$ is 
\begin{equation*} 
R^1(\A_m^{m-2})=L_v\cup L_h \cup \bigcup_{1\le i\le m} L_i\cup \bigcup_{1\le i<j\le m} L_{i,j}. 
\end{equation*}
\end{proposition}
\begin{proof}[Sketch of proof]
Write $\A=\A_m^{m-2}$. It suffices to show that $R^1(\A)$ has no components other than those recorded in the statement of the proposition. 

Let $c\A$ be the cone of $\A$, the central hyperplane arrangement in $\C^3$ defined by the polynomial 
$z(y-x) \prod_{i=1}^m[(x-a_iz)(y-a_iz)]$. If we denote the generators of $H^1(M(\A))$ by $e_i$, $1\le i \le 2m+1$, and those of $H^1(M(c\A))$ by the same symbols, together with $e_0$ corresponding to the additional hyperplane $\{z=0\}$, then 
from \cite[Corollary 2.5]{Y1995}, \cite[Theorem 2.9]{Falk}, 
\[
\tilde\omega=\sum_{i=0}^{2m+1} a_ie_i \in R^1(c\A)\quad  \Longleftrightarrow \quad \omega=\sum_{i=1}^{2m+1} a_ie_i \in R^1(\A)\  \text{and} \   \sum_{i=0}^{2m+1} a_i=0.
\]

Components of $R^1(c\A)$ arise from multinet structures on subarrangements of $c\A$, see \cite{FY}. If $\mathcal S$ is such a subarrangement, then, as noted in the proof of \cite[Theorem 2.4]{FY}, $\mathcal S$ admits a nontrivial partition that is neighborly in the sense of \cite{Falk}. 
Communicating subarrangements of $c\A$ by the linear forms defining their hyperplanes, 
$\mathcal{S}_v=\{z,x-a_1z,\dots,x-a_mz\}$, $\mathcal{S}_h=\{z,y-a_1z,\dots,y-a_mz\}$, $\mathcal{S}_i=\{z,x-a_iz,y-a_iz\}$ ($1\le i\le m$), and 
$\mathcal{S}_{i,j}=\{z,x-a_iz,x-a_jz,y-a_iz,y-a_jz,y-x\}$  ($1\le i<j\le m$) yield components $\widetilde L_v, \widetilde L_h, \widetilde L_i, \widetilde L_{i,j}$ of $R^1(c\A)$ corresponding to the asserted components of $R^1(\A)$. The proof of the proposition may be completed by showing that no other subarrangement of $c\A$ admits a nontrivial neighborly partition.   
We leave this as an exercise for the reader.
\end{proof}

Now let $\b{c}=(c_1,\dots,c_{n-2})\in M(\cC_{n-2})$ be a point in the complement of the type C toric arrangement $\cC_{n-2}$. Corresponding to $\b{c}$, we have the discriminantal line arrangement $\A=\A_m^{m-2}$, where $m=2n-1$ and 
\begin{equation} \label{eq:ac}
(a_1,a_2,a_3,\dots,a_{2n-2},a_{2n-1})=(0,1,-1,c_1^{},c_1^{-1},\dots,c_{n-2}^{},c_{n-2}^{-1}).
\end{equation}
Viewing the type C discriminantal toric arrangement $\cC=\cC_n^{n-2}$ 
as an arrangement of curves in $\C^2$, $\A$ is a subarrangement. 
Let $\varphi\colon M(\cC) \to M(\A)$ be the inclusion of the complement of $\cC$ in that of $\A$. 

\begin{lemma} \label{lem:AtoC}
The inclusion map $\varphi\colon M(\cC) \to M(\A)$ induces an embedding
\begin{equation*} \label{eq:AtoC}
\varphi^*\colon R^1(\A) \mathrel{\lhook\mkern-3.5mu\relbar\mkern-4.5mu\rightarrow} R^1(\cC).
\end{equation*}
\end{lemma}
\begin{proof}
Recall that $H^*(M(\A))$ has generators $\lambda_1,\mu_1,\dots,\lambda_{m},\mu_{m},\alpha$, and relations $\lambda_i\cdot\lambda_j,\mu_i\cdot\mu_j$ ($1\le i<j\le m$), and $(\lambda_i-\alpha)(\mu_i-\alpha)$ ($1\le i\le m$), where $\lambda_i=\dlog(x-a_i)$, $\mu_i=\dlog(y-a_i)$, $\alpha=\dlog(y-x)$, $m=2n-1$, and 
the constants $a_i$ are given by \eqref{eq:ac}.
From this, it follows that the set
\begin{equation*} \label{eq:A2basis}
\{\lambda_i\cdot\mu_j\ (1\le i,j\le 2n-1),\ \lambda_i\cdot\alpha\ (1\le i\le 2n-1)\}
 \end{equation*}
forms a basis for $H^2(M(\A))$. Note that the cohomology vanishes in higher degrees.

By \cite[Lemma 2.6]{MPPS}, to prove the lemma, it is enough to show that the map $\varphi^*\colon H^*(M(\A))\to H^*(M(\cC))$ is injective. The action of $\varphi^*$ on generators is 
\begin{equation} \label{eq:imphi}
\begin{aligned}
&
\begin{matrix}\varphi^*(\lambda_1)=\zeta_1,&\varphi^*(\lambda_2)=\rho_1,\\ 
&\varphi^*(\lambda_3)=\eta_1, \end{matrix}  \quad
\varphi^*(\lambda_j)=\begin{cases}\alpha_{i,n-1},&j=2i+2, 1\le i< n,\\ \beta_{i,n-1},&j=2i+3, 1\le i< n,\end{cases}\\
&
\begin{matrix}\varphi^*(\mu_1)=\zeta_2,&\varphi^*(\mu_2)=\rho_2,\\
&\varphi^*(\mu_3)=\eta_2,\end{matrix} \quad
\varphi^*(\mu_j)=\begin{cases}\alpha_{i,n},&\hskip 10pt j=2i+2, 1\le i< n,\\ \beta_{i,n},
&\hskip 10pt j=2i+3, 1\le i< n,\end{cases}\\
&\ \varphi^*(\alpha)=\alpha_{n-1,n}.
\end{aligned}
\end{equation}

From this it follows immediately that the image of a basis for $H^*(M(\A))$ under $\varphi^*$ is a subset of the basis for $H^*(M(\cC))$ recorded in \Cref{rem:basis}.
\end{proof}

\begin{remark} \label{rem:AinV}
With the exception of the component $L_{2,3}$, the $\widetilde{W}_n^{n-2}$-orbits of the images of the components of $R^1(\A)$ under the embedding $\varphi^*$ are among the components of the variety $\cV_n^k$ delineated in \eqref{eq:Vnk}. For example, consider the component $L_{4,5}$ of $R^1(\A)$, arising from the family $\{(x-a_4)(y-a_5),(x-a_5)(y-a_4),y-x\}$ of $\A$ master functions.
Since $a_4=c_1^{}$, $a_5=c_1^{-1}$, and $(x,y)=(x_{n-1},x_n)$, this is (up to nonzero constant multiples)
the family $\{f_{1,n-1}g_{1,n},\ g_{1,n-1}f_{1,n},\ f_{n-1,n}\}$ of $\cC$ master functions yielding the subspace $S^{n,n-2}_{m_2+3,2}$, 
see \eqref{eq:more-k-families} and \Cref{rem:k-master}. Hence, $\varphi^*(L_{4,5})=S^{n,n-2}_{m_2+3,2}=\iota_{n-2}^*\bigl(\kappa_1^*(S_{3,3})\bigr)$, and $\widetilde{W}_n^{n-2}\boldsymbol{\cdot} \varphi^*(L_{4,5})=\widetilde{W}^{n-2}_n\boldsymbol{\cdot} S^{n,n-2}_{m_2+3,2}$. 

Similar considerations reveal that,  
for each component $L\neq L_{2,3}$ of $R^1(\A)$, we have 
$\varphi^*(L) \subset \widetilde{W}_n^{n-2}\cdot S^{n,n-2}_{i,j}\subset R^1(\cC)$, 
as recorded in Table \ref{tab:LS}. 
\begin{center}
\renewcommand{\arraystretch}{1.3}
\begin{tabular}{ll}
\toprule
$L\subset R^1(\A)$ & $\varphi^*(L)\subset \widetilde{W}_n^{n-2}\boldsymbol{\cdot} S^{n,n-2}_{i,j}$\\
\midrule
$L_v$, $L_h$ & \qquad \quad $S^{n,n-2}_{1,1}$\\
$L_1$ & \qquad \quad $S^{n,n-2}_{2,2}$\\
$L_2$, $L_3$, $L_{1,2}$, $L_{1,3}$ & \qquad \quad $S^{n,n-2}_{3,2}$\\
$L_i$, $L_{1,i}$ $(i \ge 4)$ & \qquad \quad $S^{n,n-2}_{m_2+1,2}$\\
$L_{2,i}$, $L_{3,i}$ $(i\ge 4)$ & \qquad \quad $S^{n,n-2}_{m_2+2,2}$\\
$L_{2i+2,2i+3}$ $(1\le i\le n-2)$ & \qquad \quad $S^{n,n-2}_{m_2+3,2}$\\
$L_{i,j}$ $(i,j\ge 4, \{i,j\}\neq \{2r+2,2r+3\})$ & \qquad \quad $S^{n,n-2}_{m_2+m_3+2,2}$\\
\bottomrule
\end{tabular}
  \captionof{table}{$\varphi^*(R^1(\A)) \subset R^1(\cC)$}
\label{tab:LS}
\end{center}

\medskip

The image of the subspace $L_{2,3}\subset R^1(\A)$ in $H^1(M(\cC))$,
\[
\varphi^*(L_{2,3})=\langle \rho_1+\eta_2-\alpha,\ \eta_1+\rho_2-\alpha\rangle,
\]
is properly contained in the three-dimensional subspace $S^{n,n-2}_{1,2}$ of \eqref{eq:k-families}, 
as is the subspace $\widehat{s}_n^{\,*}(\varphi^*(L_{2,3}))$.  
The two planes $\varphi^*(L_{2,3})$ and
$\widehat{s}_n^{\,*}(\varphi^*(L_{2,3}))$ meet in the line spanned by $\langle\eta_1+\rho_2-\rho_1-\eta_2\rangle$, and together they span $S^{n,n-2}_{1,2}$.
\end{remark}

Let $\cU$ denote the variety consisting of the components of $\cV_n^{n-2}$ not contained in $\widetilde{W}_n^{n-2} \boldsymbol\cdot \varphi^*(R^1(\A))$. The variety $\cU$ may be explicitly described as follows: 
\begin{equation} \label{eq:U}
\cU= \bigcup_{i\in I} \widetilde{W}_n^{n-2} \boldsymbol\cdot S^{n,n-2}_{i,2},
\end{equation}
where $I=\{1, 4, 5, m_2+4, m_2+5, m_2+m_3+1, m_2+m_3+3\}$.

To prove \Cref{thm:Main} for rank two type C discriminantal toric arrangements, it suffices to establish the following result.

\begin{theorem} \label{thm:rank2}
Let $\cC=\cC_n^{n-2}$ be a rank two type C discriminantal toric arrangement, and let $\A=\A_{2n-1}^{2n-3}$ be the associated discriminantal line arrangement. Then
\begin{equation*} \label{eq:rank2}
R^1(\cC)=\widetilde{W}_n^{n-2} \boldsymbol\cdot \varphi^*(R^1(\A)) \cup \cU.
\end{equation*}
\end{theorem}
The proof of \Cref{thm:rank2} is given in the next section.

\section{Proof of \texorpdfstring{\Cref{thm:rank2}}{Theorem 7.4}}  \label{sec:rank2proof}

Use \eqref{eq:imphi} to identify the classes $\lambda_i,\mu_i,\alpha\in H^1(M(\A))$ with their images in $H^1(M(\cC))$ under $\varphi^*$, and write $\beta=\beta_{n-1,n}$, so that $\beta=\dlog(xy-1)$. 
Recalling that $m=2n-1$, the classes $\lambda_1,\dots,\lambda_m$, $\mu_1,\dots,\mu_m$, $\alpha$, $\beta$ form a basis for $H^1(M(\cC))$, and the products $\lambda_i\cdot\mu_j$, $\lambda_i\cdot\alpha$, $\lambda_i\cdot\beta$ $(1\le i,j\le m)$ form a basis for $H^2(M(\cC))$, see \Cref{rem:basis}. 

Let $\s=\widehat{\s}_1\cdots \widehat{\s}_{n-2} \in\widetilde{W}_n^{n-2}$, acting on the arrangement $\cC$ by inverting each of the points $c_1,\dots,c_k$. Via the correspondence \eqref{eq:ac}, the involution $\s$ may be viewed as the permutation of the index set $\{1,\dots,m\}$ which fixes $1,2,3$ and interchanges $2r+2$ and $2r+3$ for $1\le r \le n-2$.
In the notation established above, the induced action in cohomology is by permuting indices, $\s^*(\lambda_i)=\lambda_{\s(i)}$, $\s^*(\mu_i)=\mu_{\s(i)}$, $\s^*(\alpha)=\alpha$, $\s^*(\beta)=\beta$.   
We record the relations in $H^*(M(\cC))$ in these terms. By \Cref{thm:cohoCnk}, we have $\lambda_i\cdot\lambda_j=\mu_i\cdot\mu_j=0$ for all $i,j$, and the products $\mu_i\cdot\alpha, \mu_i\cdot\beta, \alpha\cdot\beta\in H^2(M(\cC))$ are expressed in the aforementioned basis as follows:
\begin{equation}\label{eq:rank2rels}
\begin{aligned}
\mu_i\cdot\alpha &= \lambda_i\cdot\alpha-\lambda_i\cdot\mu_i \quad (1\le i\le m), \\
\mu_1\cdot\beta&=-\lambda_1\cdot\beta,\\
\mu_i\cdot\beta &= \lambda_{\s(i)}\cdot\beta-\lambda_{\s(i)}\cdot\mu_i-\lambda_1\cdot\beta \quad  (2\le i\le m), \\
\alpha\cdot\beta&=\lambda_2\cdot\beta+\lambda_3\cdot\beta-\lambda_2\cdot\alpha-\lambda_3\cdot\alpha-\lambda_1\cdot\beta.  
\end{aligned}
\end{equation}

Let $X_1,\dots,X_m,Y_1,\dots,Y_m,A,B$ be the basis of $\mathrm{Hom}(H^1(M(\cC)),\C)$ dual to the basis  $\lambda_1,\dots,\lambda_m$, $\mu_1,\dots,\mu_m$, $\alpha$, $\beta$ of $H^1(M(\cC))$. Then
$\omega\in H^1(M(\cC))$ may be expressed as $\omega=\sum_{i=1}^m\bigl(X_i(\omega)\lambda_i+Y_i(\omega)\mu_i\bigr)+A(\omega)\alpha+B(\omega)\beta$. 
For linear functionals $F,G$ on $H^1(M(\cC))$ and $\omega,\gamma\in H^1(M(\cC))$, set 
\[
|F,G|(\omega,\gamma)=F(\omega)G(\gamma)-F(\gamma)G(\omega)=\det\begin{pmatrix}F(\omega)&F(\gamma)\\ G(\omega)&G(\gamma)\end{pmatrix}.
\]
When $\omega$ and $\gamma$ are understood, we write $|F,G|=|F,G|(\omega,\gamma)$. 
Using \eqref{eq:rank2rels}, a direct computation shows that the coefficients of $\omega\cdot\gamma$ in the basis $\{\lambda_i\cdot\mu_j,\lambda_i\cdot\alpha, \lambda_i\cdot\beta\}$ for $H^2(M(\cC))$ are, up to sign, as follows:
\begin{equation} \label{eq:rank2coefs}
\begin{array}{ll}
\text{\underline{basis element}}&\text{\underline{coefficient}}\\[2pt]
\lambda_i\cdot\mu_j\ \ (j\notin\{i,\s(i)\}) & |X_i,\ Y_j|,\\[2pt]
\lambda_i\cdot\mu_i & |X_i+A+\epsilon_iB,\ Y_i|,\\[2pt]
\lambda_i\cdot\mu_{\s(i)}\ \ (i\ge4) & | X_i+B,\ Y_{\s(i)}|,\\[2pt]
\lambda_i\cdot\alpha & |X_i+Y_i+\epsilon_iB,\ A|,\\[2pt]
\lambda_i\cdot\beta\ \ (i\ge2) & |X_i+Y_{\s(i)}+\epsilon_iA,\ B|,\\[2pt]
\lambda_1\cdot\beta & |X_1-Y_1-A-\sum_{j\ge2}Y_j,\ B|,
\end{array}
\end{equation}
where $\epsilon_i=1$ if $i\in\{2,3\}$ and $\epsilon_i=0$ otherwise. 
For example, the coefficient of $\lambda_4\cdot\mu_{\s(4)}=\lambda_4\cdot\mu_5$ arises from the products $\lambda_4\cdot\mu_5$ and $\mu_5\cdot\beta=\lambda_4\cdot\beta-\lambda_4\cdot\mu_5-\lambda_1\cdot\beta$, and is given by $|X_4,Y_5|-|Y_5,B|=|X_4+B,Y_5|$.

Now assume that $\omega$ is a nonzero element in $R^1(\cC)$. From \eqref{eq:R1}, there is an element $\gamma\notin\langle\omega\rangle$ with $\omega\cdot\gamma=0$, that is, the plane $Q=\langle\omega,\gamma\rangle \subset H^1(M(\cC))$ is isotropic. Thus, to prove \Cref{thm:rank2}, it is enough to show that each isotropic plane $Q$ is contained in $\widetilde{W}_n^{n-2}\boldsymbol\cdot\varphi^*(R^1(\A))$ or in $\cU$.

Define $c\colon H^1(M(\cC)) \to \C^2$ by  $c(\omega)=(A(\omega),B(\omega))$. 
If $c(Q)\subseteq\C\times0$, then $Q$ lies in the image of $\varphi^*$, which consists of the classes $\omega$ with $B(\omega)=0$ by the proof of \Cref{lem:AtoC}. Then $Q=\varphi^*(Q')$ for a plane $Q'\subset H^1(M(\A))$, which is isotropic since $\varphi^*$ is injective. Consequently, $Q'$ lies in a component $L$ of $R^1(\A)$ by \Cref{thm:SVr2}, and $Q\subseteq\varphi^*(L)$.

If $c(Q)\subseteq0\times\C$, consider the automorphism $\widehat{s}_n \in \widetilde{W}_n^{n-2}$ induced by inverting $y=x_n$, which interchanges the curves $y=x$ and $xy=1$. Since $\widehat{s}_n^{\,*}(\alpha)=\beta-\mu_1$, $\widehat{s}_n^{\,*}(\beta)=\alpha-\mu_1$, and the images of other basis elements do not involve $\alpha$ or $\beta$, we have $c\circ\widehat{s}_n^{\,*}(\omega)=(B(\omega),A(\omega))$.   
Hence $c(\widehat s_n^{\,*}(Q))\subseteq\C\times0$, and $\widehat{s}_n^{\,*}(Q)\subseteq \varphi^*(L)$ for some component $L$ of $R^1(\A)$ by the previous case. Consequently, $Q \subseteq \widehat{s}_n^{\,*}(\varphi^*(L))$ since $\widehat{s}_n$ is an involution.

The remaining case is addressed by the following lemma. 
Recall the description of the variety $\cU$ from \eqref{eq:U}. 

\begin{lemma} \label{lem:rank2-U}
Let $Q\subset H^1(M(\cC))$ be an isotropic plane such that $c(Q)$ is contained in neither $\C\times0$
nor $0\times\C$. Then $Q$ is contained in a component of $\cU$.
\end{lemma}

\begin{proof}
Restrict the coordinate functionals to $Q$, and view $X_i,Y_i,A,B$ as elements of the two-dimensional dual space $Q^*$.
These span $Q^*$, and $A,B\neq0$ by hypothesis. 
Write $F\parallel G$ if $F,G\in Q^*$ are linearly dependent. 
For a basis $\{\omega,\gamma\}$ of $Q$, the determinant $|F,G|=|F,G|(\omega,\gamma)$ vanishes if and only if $F\parallel G$. 
Since $\omega\cdot\gamma=0$, \eqref{eq:rank2coefs} gives $F\parallel G$ for each of the pairs listed there, that is,
\[
\begin{array}{rlrl}
\text{(i)}&X_i\parallel Y_j\ \text{for}\ j\notin\{i,\s(i)\},\qquad\qquad
&\text{(iv)}&A\parallel X_i+Y_i+\epsilon_iB,\\
\text{(ii)}&Y_i\parallel X_i+A+\epsilon_iB,
&\text{(v)}&B\parallel X_i+Y_{\s(i)}+\epsilon_iA\ \text{for}\  i\ge 2,\\
\text{(iii)}&Y_{\s(i)}\parallel X_i+B\ \text{for}\ i\ge4,
&\text{(vi)}&B\parallel X_1-Y_1-A-\sum_{j\ge2}Y_j.
\end{array}
\]
Since $\s(\s(i))=i$ and $\epsilon_{\s(i)}=\epsilon_i$, we may also apply (ii)--(v) with $\s(i)$ in place of $i$.
For example, we obtain $B\parallel X_{\s(i)}+Y_i+\epsilon_iA$ from (v).

\subsubsection*{Case 1: $A$ and $B$ are linearly independent}\ 

Using the basis $\{A,B\}$ of $Q^*$, write $X_i=u_iA+v_iB$. 
For $i\ge 2$, (iv) gives $Y_i \in -X_i-\epsilon_iB+\langle A \rangle$, 
and applying $s$ to (v) yields 
$Y_i \in -X_{\s(i)}-\epsilon_i A+\langle B \rangle$, so $Y_i=-(u_{\s(i)}+\epsilon_i)A-(v_i+\epsilon_i)B$. By (iv), $Y_1=wA-v_1B$ for some $w\in\C$.
By (vi), the $A$-coefficient of $X_1-Y_1-A-\sum_{j\ge2}Y_j$ vanishes. Since $\s$ permutes $\{1,\dots,m\}$, so that $\sum_{j\ge2}u_{\s(j)}=\sum_{j\ge2}u_j$, this gives
\begin{equation} \label{eq:case1}
u_1-w+1+\sum_{i\ge2}u_i=0.
\end{equation}

Let $\{e_A,e_B\}$ be the basis of $Q$ dual to $\{A,B\}$. Then $X_i(e_A)=u_i$,  $X_i(e_B)=v_i$, and $Q=\langle e_A,e_B\rangle$ is determined by the $u_i$, $v_i$, and $w$.
For $i\ge4$, (ii) and (iii) read $v_i(u_{\s(i)}-u_i-1)=0$ and $u_i(v_{\s(i)}-v_i-1)=0$, and the same holds with $i$ and $\s(i)$ interchanged.
If $v_i,v_{\s(i)}\neq0$, these give $u_{\s(i)}-u_i=1=u_i-u_{\s(i)}$, which is impossible; similarly, one of $u_i,u_{\s(i)}$ vanishes. 
Interchanging $i$ and $\s(i)$ if necessary, assume $v_{\s(i)}=0$. 
If $v_i=0$, then $u_i=u_{\s(i)}=0$. 
If $v_i\neq0$ and $u_i=0$, then $u_{\s(i)}=1$ and $v_i=1$. 
If $v_i\neq0\neq u_i$, then $u_{\s(i)}=0$, $u_i=-1$, and $v_i=-1$. 
Thus $(X_i,X_{\s(i)})$ is $(0,0)$, $(B,A)$, or $(-A-B,0)$.

Suppose $(X_i,X_{\s(i)})=(B,A)$ for some $i\ge4$. 
Then $Y_i=-A-B$ and $Y_{\s(i)}=0$, and by (i), each $Y_j$ with $j\notin\{i,\s(i)\}$ is parallel to both $X_{\s(i)}=A$ and $X_i=B$, hence vanishes.
Thus the formulas for $Y_j$ above give $X_2=X_3=-A-B$, $X_j=0$ for
$4\le j \neq i$
(using $Y_j=Y_{\s(j)}=0$), and $w=v_1=0$ (using $Y_1=0$). 
Then (i) gives $X_1=u_1A\parallel Y_i=-A-B$, so $u_1=0$, and
\[
Q=\langle\,\alpha+\lambda_{\s(i)}-\lambda_2-\lambda_3-\mu_i,\ \
\beta+\lambda_i-\lambda_2-\lambda_3-\mu_i\,\rangle.
\]
For $i=4$, this is the subspace $S=\widehat\sigma_{n-1,n}^{\,*}(S^{n,n-2}_{m_2+m_3+1,2})\subset\cV_n^{n-2}$, see \eqref{eq:more-k-families} and \eqref{eq:Vnk}. For $i>4$, the plane $Q$ is obtained from the action 
of $W_{n-2}\subset \widetilde{W}_n^{n-2}$ on $S$. 

If $(X_i,X_{s(i)})=(-A-B,0)$, then $Y_i=B$ and $Y_{s(i)}=A$.
The automorphism $\widehat \sigma_{n-1,n}^{\,*}$ interchanges $\lambda_j$ and $\mu_j$ for all $j$ and fixes $\alpha$ and $\beta$, 
inducing an automorphism
interchanging the functionals $X_j$ and $Y_j$ and preserving $A$ and $B$.
Hence $\widehat \sigma_{n-1,n}^{\,*}(Q)$ is an isotropic plane as in the previous case, and $Q$ is the image under $\widehat \sigma_{n-1,n}^{\,*}$ of the plane found there:
\[
Q=\langle\,\alpha-\lambda_i+\mu_{\s(i)}-\mu_2-\mu_3,\ \ \beta-\lambda_i+\mu_i-\mu_2-\mu_3\,\rangle,
\]
For $i=4$, this is $S^{n,n-2}_{m_2+m_3+1,2}$.
In both cases, $Q\in\widetilde{W}_n^{n-2}\boldsymbol{\cdot}S^{n,n-2}_{m_2+m_3+1,2}$.

Otherwise, $X_i=Y_i=0$ for all $i\ge4$. 
For $i=2,3$, since $\s(i)=i$ and $\epsilon_i=1$, the formula  
$Y_i=-(u_{\s(i)}+\epsilon_i)A-(v_i+\epsilon_i)B$
gives $Y_i=-X_i-A-B$.
Then (i) gives $X_i\parallel Y_j$ for $1\le i\neq j\le 3$, 
(ii) holds automatically for $i=2,3$ and gives $v_1(w+u_1+1)=0$ for $i=1$, 
and \eqref{eq:case1} reads $u_1-w+1+u_2+u_3=0$.

If $Y_2=Y_3=0$, then $X_2=X_3=-A-B$, and $X_2 \parallel Y_1$ gives $w=-v_1$. Then \eqref{eq:case1} gives $u_1+v_1=1$, and the case $i=1$ of (ii) yields $v_1(u_1-v_1+1)=0$.
Thus, $(u_1,v_1,w)$ is either $(1,0,0)$ or $(0,1,-1)$, and $Q$ is one of
\[
\begin{gathered}
\langle\,\alpha+\lambda_1-\lambda_2-\lambda_3,\ \beta-\lambda_2-\lambda_3\,\rangle=\widehat \sigma_{n-1,n}^{\,*}(S^{n,n-2}_{4,2}),\\
\langle\,\alpha-\mu_1-\lambda_2-\lambda_3,\ \beta+\lambda_1-\mu_1-\lambda_2-\lambda_3\,\rangle
=\widehat \sigma_{n-1,n}^{\,*}(\widehat{s}_{n-1}^{\,*}(S^{n,n-2}_{4,2})).
\end{gathered}
\]

If $Y_2,Y_3$ are linearly independent, then $X_1\parallel Y_2,Y_3$ implies $X_1=0$ and $Y_1=wA$. 
If $w\neq0$, then $X_2,X_3\parallel Y_1$, so $X_2,X_3 \in \langle A \rangle$.
Therefore, $Y_2=-X_2-A-B$ and $Y_3=-X_3-A-B$ are not in $\langle A \rangle$, and $X_2 \parallel Y_3$, $X_3\parallel Y_2$ force $X_2=X_3=0$, so $Y_2=Y_3$, a contradiction. 
Thus $w=0$ and \eqref{eq:case1} gives $u_2+u_3=-1$. 
Writing $X_2=aA+dB$ and $X_3=(-1-a)A+eB$, the conditions $X_2\parallel Y_3$ and $X_3\parallel Y_2$ read $a(d+e+1)=0$ and $(a+1)(d+e+1)=0$, so $d+e=-1$. 
Thus $X_2+X_3=-A-B$, $Y_2=X_3$, and $Y_3=X_2$, so that each $q\in Q$ satisfies
\begin{equation}\label{eq:S12}
q=B(q)(\beta-\alpha)+X_2(q)(\lambda_2+\mu_3-\alpha)+X_3(q)(\lambda_3+\mu_2-\alpha)\in S^{n,n-2}_{1,2}.
\end{equation}

Finally, suppose $Y_2$, $Y_3$ are linearly dependent and not both zero.
In this instance, one can check that $X_1,X_2,X_3 \in \langle A+B \rangle$.
This implies in particular that $v_1=u_1$, so that $Y_1=wA-u_1B$, and (ii) with $i=1$ yields $u_1(w+u_1+1)=0$.
If $X_2$ or $X_3$ is nonzero, then $X_2\parallel Y_1$ or $X_3\parallel Y_1$ gives $w=-u_1$. This and $u_1(w+u_1+1)=0$ gives $u_1=w=0$, and \eqref{eq:case1} gives $X_2+X_3=-A-B$. 
Hence $X_1=Y_1=0$, $Y_2=X_3$ and $Y_3=X_2$, so each $q \in Q$ satisfies \eqref{eq:S12}, and $Q \subseteq S^{n,n-2}_{1,2}$. 
If $X_2=X_3=0$, then \eqref{eq:case1} gives $u_1-w+1=0$ and $u_1(w+u_1+1)=0$, so $(u_1,w)$ is $(0,1)$ or $(-1,0)$, and $Q$ is one of
\[
\begin{gathered}
\langle\,\alpha+\mu_1-\mu_2-\mu_3,\ \beta-\mu_2-\mu_3\,\rangle=S^{n,n-2}_{4,2},\\
\langle\,\alpha-\lambda_1-\mu_2-\mu_3,\ \beta-\lambda_1+\mu_1-\mu_2-\mu_3\,\rangle
=\widehat{s}_{n-1}^{\,*}(S^{n,n-2}_{4,2}).
\end{gathered}
\]

\subsubsection*{Case 2: $A$ and $B$ are linearly dependent}\ 

In this instance, $B=bA$ for some $b\neq0$. 
Choose $D\in Q^*\smallsetminus \langle A \rangle$.
By (iv)--(vi), $X_i+Y_i\in \langle A \rangle$, $X_i+Y_{\s(i)}\in \langle A \rangle$ for $i\ge2$, and $X_1-Y_1-\sum_{j\ge2}Y_j\in \langle A \rangle$.
Thus we may write $X_i=\xi_iA+t_iD$ and $Y_i=\chi_iA-t_iD$, where $t_{\s(i)}=t_i$ and
\begin{equation} \label{eq:case2sum}
2t_1+\sum_{j\ge2}t_j=0.
\end{equation}

Let $N=\{i\mid t_i\neq0\}$, so that $X_i,Y_i\notin \langle A \rangle$ for $i\in N$ and $\s(N)=N$. 
The fact that $\dim Q^*=2$ implies that $N$ is nonempty. 
If $i \notin N$, then $\s(i) \notin N$, and for $j \in N$, (i) gives $X_i\parallel Y_j$ and $X_j\parallel Y_i$, so $X_i=Y_i=0$.
Note that if $t \neq 0$, then $pA+tD\parallel qA-tD$ if and only if $p+q=0$.
Hence, using $B=bA$ and $t_{\s(i)}=t_i$, we obtain for $i\in N$
\begin{equation} \label{eq:case2}
\begin{aligned}
\xi_i+\chi_i&=-1-\epsilon_ib &&\text{by (ii)},\\
\xi_i+\chi_{\s(i)}&=-b &&\text{by (iii), if } i\ge4, 
\end{aligned}
\end{equation}
and (i) gives $\xi_i+\chi_j=0$ for $i,j\in N$ with $j\notin\{i,\s(i)\}$. 

Since $\s(N)=N$, the set $N$ is a union of some of the sets
$\{1\}$, $\{2\}$, $\{3\}$, and $\{i,\s(i)\}$ $(i\ge4)$. 
By \eqref{eq:case2sum}, $N$ is not a single class. 
If $N$ contains three such sets, 
then for $i,j,l\in N$ in distinct sets, (i) gives $X_i \parallel Y_j \parallel X_l \parallel Y_i$, and since these are nonzero, $X_i \parallel Y_i$. 
The note above then implies that $\xi_i+\chi_i=0$ for all $i\in N$. 
However, for $i\in N\smallsetminus\{2,3\}$, we have $\epsilon_i=0$, and \eqref{eq:case2} gives $\xi_i+\chi_i=-1$, a contradiction.
Thus $N=K_1 \sqcup K_2$ is the union of two of the aforementioned sets. 
By (i), $X_i \parallel Y_j$ and $X_j \parallel Y_i$ for all $i \in K_1$ and $j \in K_2$.

If $N=\{2\}\sqcup\{3\}$, then \eqref{eq:case2sum} gives $t_3=-t_2$, so $X_2$ and $Y_3$ have the same $D$-coefficient, as do $X_3$ and $Y_2$. 
It follows that $Y_3=X_2$ and $Y_2=X_3$.
Furthermore, $X_2+X_3=X_2+Y_2=(\xi_2+\chi_2)A=-(1+b)A=-A-B$ by \eqref{eq:case2}. 
Since, additionally, $X_1=Y_1=0$, each $q \in Q$ satisfies \eqref{eq:S12}, and $Q\subseteq S^{n,n-2}_{1,2}$. 

If $N=K_1 \sqcup K_2\neq\{2\}\sqcup\{3\}$, we claim that $b=1$.
If $K_1=\{i,s(i)\}$ for some $i\ge 4$, let $j\in K_2$. 
Then $Y_i$ and $Y_{\s(i)}$ are both parallel to $X_j$ and have the same $D$-coefficient $-t_i$, so $Y_{\s(i)}=Y_i$, and 
\eqref{eq:case2} gives $-1=\xi_i+\chi_i=\xi_i+\chi_{\s(i)}=-b$.
If $N=\{1\}\sqcup\{k\}$ for $k \in \{2,3\}$, then \eqref{eq:case2sum} gives $t_k=-2t_1$, $Y_k=2X_1$, and $X_k=2Y_1$.
Hence $X_k+Y_k=2(X_1+Y_1)$.
Since $X_l+Y_l=(\xi_l+\chi_l)A$ for all $l$, \eqref{eq:case2} gives $X_1+Y_1=-A$ and $X_k+Y_k=-(1+b)A$, and we again obtain $b=1$.

Since $b=1$, \eqref{eq:case2} gives $X_l+Y_l=-(1+\epsilon_l)A$ for all $l\in N$.
Fix $i\in K_1$, and set $U=X_i/(1+\epsilon_i)$ and $V=Y_i/(1+\epsilon_i)$, so that $U+V=-A$. 
Since $U \notin \langle A\rangle$, the set $\{U,V\}$ is a basis of $Q^*$.
If $K_1=\{i,\s(i)\}$, then 
$X_i, X_{s(i)}\parallel Y_j$ and $Y_i, Y_{s(i)}\parallel X_j$ for $j\in K_2$.
Since $t_{\s(i)}=t_i$, these pairs have the same nonzero $D$-coefficients, so $X_{\s(i)}=X_i$ and $Y_{\s(i)}=Y_i$.
Thus $X_l=(1+\epsilon_l)U$ and $Y_l=(1+\epsilon_l)V$ for $l \in K_1$.
For $j \in K_2$, (i) gives $Y_j \parallel U$ and $X_j \parallel V$, so $Y_j=pU$ and $X_j=qV$ for some $p,q \in \C$. Since $pU+qV=X_j+Y_j=-(1+\epsilon_j)A=(1+\epsilon_j)(U+V)$ and $\{U,V\}$ is a basis, we have $p=q=1+\epsilon_j$.
Thus $X_j=(1+\epsilon_j)V$ and $Y_j=(1+\epsilon_j)U$ for $j\in K_2$, and $A=B=-U-V$.
Since $Q$ is spanned by the basis dual to $\{U,V\}$, it follows that
\[
Q=\Bigl\langle\,\sum_{l\in K_1}(1+\epsilon_l)\lambda_l+\sum_{l\in K_2}(1+\epsilon_l)\mu_l-\alpha-\beta,\ \
\sum_{l\in K_2}(1+\epsilon_l)\lambda_l+\sum_{l\in K_1}(1+\epsilon_l)\mu_l-\alpha-\beta\,\Bigr\rangle.
\]
This plane is in the $\widetilde{W}_n^{n-2}$-orbit of
\[
\begin{array}{ll}
S^{n,n-2}_{5,2} & \text{if } K_1\sqcup K_2=\{1\}\sqcup\{2\}\text{ or }\{1\}\sqcup\{3\},\\[2pt]
S^{n,n-2}_{m_2+4,2} & \text{if } K_1\sqcup K_2=\{1\}\sqcup\{i,\s(i)\},\\[2pt]
S^{n,n-2}_{m_2+5,2} & \text{if } K_1\sqcup K_2=\{2\}\sqcup\{i,\s(i)\}\text{ or }\{3\}\sqcup\{i,\s(i)\},\\[2pt]
S^{n,n-2}_{m_2+m_3+3,2} & \text{if } K_1\sqcup K_2=\{i,\s(i)\}\sqcup\{j,\s(j)\}.
\end{array}
 \]
For instance, $K_1=\{2\}$, $K_2=\{1\}$ gives $\langle 2\lambda_2+\mu_1-\alpha-\beta,\ \lambda_1+2\mu_2-\alpha-\beta\rangle=S^{n,n-2}_{5,2}$.

In all cases, $Q$ is contained in a component of $\cU$. This completes the proof of \Cref{lem:rank2-U}, and hence that of \Cref{thm:rank2} as well.
\end{proof}

\begin{ack}
Computations with Macaulay2 \cite{M2} were helpful in identifying components of the resonance varieties studied in this paper. 
\end{ack}

\end{document}